\documentclass[10pt,leqno]{siamart250211}
\usepackage{amssymb}
\usepackage{amsfonts}
\usepackage{amsmath}
\usepackage{mathrsfs}
\usepackage{enumitem}
\usepackage{graphicx}
\usepackage{ifthen}
\usepackage[margin=0.6in]{geometry}
\usepackage{microtype}
\hypersetup{hidelinks}
\setlist{itemsep=1pt,topsep=2pt,parsep=0pt,partopsep=0pt}
\providecommand{\U}[1]{\protect\rule{.1in}{.1in}}

\newcommand{\normi}[3]{\norm{#1}_{
		\ifthenelse{\equal{#2}{1}}{H_0^1\pr{\mathcal{O}_{#3}}}{%
			\ifthenelse{\equal{#2}{-1}}{H^{-1}\pr{\mathcal{O}_{#3}}}{}}}}

\newsiamremark{remark}{Remark}

\DeclareMathOperator{\Dom}{Dom}
\DeclareMathOperator{\Ran}{Ran}

\newcommand{\cS}{\mathcal S}

\newcommand{\cK}{\mathcal K}

\newcommand{\bone}{\mathbf 1}

\allowdisplaybreaks

\author{Ionu\c{t} Munteanu\thanks{Department of Mathematics, ``Alexandru Ioan Cuza'' University of Ia\c{s}i, and ``Octav Mayer'' Institute of Mathematics of the Romanian Academy, 700506 Ia\c{s}i, Romania (\email{ionut.munteanu@uaic.ro}). Corresponding author.}
\and Miroslav Krstic\thanks{Department of Mechanical and Aerospace Engineering, University of California, San Diego, La Jolla, CA 92093-0411, USA (\email{mkrstic@ucsd.edu}).}}
\title{Gramian-Induced Fredholm Transformations for Boundary Feedback: Linearized Kuramoto--Sivashinsky Equation}
\headers{Gramian-induced Fredholm backstepping}{I. Munteanu and M. Krstic}

\begin{document}

    \maketitle

\begin{abstract}
We study boundary feedback for a hinged linearized Kuramoto--Sivashinsky equation with a single boundary moment actuator, aiming to realize an exact change of the differential generator so that the closed-loop operator is similar to the plant operator with an added second-order diffusion term and a finite-rank unstable-mode correction. Starting from finite-dimensional pole placement, resolvent columns form invertible Cauchy-type matrices whose positive Gramians yield exact feedback gains updated recursively via a Schur-complement identity. In the infinite-dimensional limit, the unweighted Gramian is compact and lacks a bounded inverse on the pivot space, whereas Sobolev weights normalize the column map into an identity-plus-compact Fredholm operator. Using an entire-function completeness proof and weighted Hilbert--Schmidt estimates, we show that this map is an isomorphism. Thus, the Fredholm transformation is generated by Gramian pole placement rather than postulated independently. We prove convergence of the normalized finite sections and their inverses, convergence of the finite feedbacks in the energy-space dual, and uniform-in-time convergence of the Galerkin trajectories. The limiting feedback is bounded on the energy space and decomposes into a spring at the actuated end plus a lower-order spectral correction. Finally, we distinguish this positive column Gramian from the nonsymmetric generalized Gramian of spectral backstepping and derive its Sylvester identity.
\end{abstract}



	
	\section{Introduction}\label{sec:intro}
	
	\subsection{From boundary pole placement to a change of differential operator}
	
	Boundary feedback is often designed to move the unstable eigenvalues of a
	distributed-parameter system into the stable half-plane. In this paper we
	pursue a more structured objective. We consider the hinged linearized Kuramoto--Sivashinsky (KS) equation with a boundary moment actuator,
	\begin{equation}\label{eq:pde}
	y_t+y_{xxxx}{{}+a\,y_{xx}}-\mu y=0,\qquad
	y(t,0)=y(t,1)=y_{xx}(t,0)=0,\qquad y_{xx}(t,1)=\kappa u(t),
	\end{equation}
	and seek a feedback law for which the closed-loop generator is similar to
	a prescribed differential operator containing an additional second-order
	term. In other words, the feedback is designed not merely to stabilize the
	spectrum, but to realize an exact change in the diffusion part of the
	generator.
	
	The distinction is substantial. The added second-order term is an
	unbounded perturbation of the fourth-order plant operator. Consequently,
	the problem is not covered by an argument that treats the feedback as a
	bounded perturbation or merely shifts finitely many eigenvalues. The
	construction must simultaneously control the full high-frequency spectrum,
	handle the finitely many unstable low-frequency modes, and produce a
	well-defined feedback on the natural energy space.
	
	The sine eigenfunctions reduce the plant to a diagonal infinite-dimensional
	system with eigenvalues growing like the fourth power of the mode number and
	boundary-control coefficients growing linearly. There are only finitely many
	unstable modes. We choose their target poles separately and prescribe the
	remaining target poles so that the stable tail coincides with the spectrum
	of the plant operator augmented by a positive second-order diffusion
	term. The main theorem proves that this spectral design is realized by a
	bounded boundary feedback for every positive actuator gain and every
	diffusion parameter outside an explicitly described locally finite
	resonance set.
	
	\subsection{The central mechanism: a Gramian generates the Fredholm map}
	\label{subsec:program}
	
	The main contribution is the construction of a Fredholm similarity from
	finite-dimensional Gramian pole placement. The order of the construction
	is important: we do not begin by guessing an integral transformation and
	then solve a kernel equation. Instead, the desired spectrum determines
	the resolvent columns, and these columns determine both the finite
	Gramians and the eventual transformation.
	
	The argument has four linked stages.
	
	\smallskip
	\noindent\textbf{1. Spectral data determine the columns.}
	For each prescribed target pole, the modal resolvent equation determines
	a state vector. These vectors are the candidate eigenvectors of the
	closed-loop system. Their finite truncations form Cauchy-type matrices.
	The Cauchy structure gives exact invertibility at every finite dimension.
	
	\smallskip
	\noindent\textbf{2. The columns determine the finite Gramian feedback.}
	The positive Gramian is the Gram matrix of the resolvent columns. It
	rewrites the exact finite pole-placement gain in Gramian form. Thus the
	Gramian is not an auxiliary object introduced after the feedback has been
	found: it is the natural quadratic object associated with the family of
	spectral columns that realizes the target poles.
	
	\smallskip
	\noindent\textbf{3. The infinite Gramian leads to a weighted Fredholm map.}
	The infinite synthesis operator formed from the same columns is compact on
	the unweighted pivot space. Its positive column Gramian is therefore
	compact and has no bounded inverse there. This is the obstruction to
	passing directly to the limit in the finite Gramian formula. The remedy is
	to use the Sobolev weights dictated by the diagonal size of the columns.
	In the corresponding energy coordinates, the normalized synthesis and
	analysis maps become identity plus Hilbert--Schmidt operators. They are
	therefore Fredholm of index zero.
	
	\smallskip
	\noindent\textbf{4. Completeness closes the Fredholm argument and defines
		the limiting feedback.}
	The Fredholm property alone gives invertibility only after injectivity
	has been established. We prove completeness of the resolvent columns by
	an entire-function argument adapted to the fourth-order eigenvalue growth.
	This supplies the required injectivity. The normalized Fredholm maps are
	then isomorphisms, and their inverses define the infinite-dimensional
	feedback on the energy space. The finite normalized inverses and the
	finite gains converge in the appropriate operator topologies.
	
	This chain is the guiding principle of the paper:
	\[
	\begin{aligned}
	\text{target spectrum}
	&\longrightarrow \text{resolvent columns}\\
	&\longrightarrow \text{finite Gramian pole placement}\\
	&\longrightarrow \text{weighted Fredholm map}\\
	&\longrightarrow \text{limiting boundary feedback}.
	\end{aligned}
	\]
	The Fredholm transformation is therefore Gramian-induced: it is the
	normalized infinite-dimensional limit of the finite column maps used in
	Gramian pole placement.
	
	\subsection{Why the finite-dimensional construction is generative}
	\label{subsec:finite-generates}
	
	The finite-dimensional level contains the algebraic mechanism in its
	complete form. For every $M$, the Cauchy matrix $V_M$ is invertible and
	satisfies the exact intertwining identity
	\[
	A_MV_M+B_M\mathbf 1_M^*=V_M\Gamma_M.
	\]
	Consequently, the feedback $K_M=\mathbf 1_M^*V_M^{-1}$ gives
	\[
	A_M+B_MK_M=V_M\Gamma_MV_M^{-1},
	\qquad
	K_M=g_M^*W_M^{-1},\quad W_M=V_MV_M^*.
	\]
	These are exact identities, not asymptotic statements and not merely
	numerical pole-placement observations. They show that the finite Gramian
	feedback and the finite spectral similarity are two expressions of the
	same matrix construction.
	
	There is also a precise sense in which the construction is compatible
	across dimensions. The matrix $V_M$ is the upper-left block of $V_{M+1}$;
	therefore the passage from $M$ to $M+1$ is governed by a Schur complement,
	which gives an explicit update formula for $K_{M+1}$ in terms of $K_M$ and
	the new row and column. Thus the finite-dimensional feedbacks form a
	constructive sequence: each new target pole adds one resolvent column and
	updates the previous gain without changing the previously defined block
	of the spectral map.
	
	The infinite-dimensional Fredholm operator is obtained only after this
	finite construction has been assembled into the synthesis map and the
	Sobolev weights have been applied. In particular, the normalized finite
	sections are not unrelated approximants chosen after the fact: they are
	exactly the weighted coordinate representations of the original $V_M$.
	Their convergence to an identity-plus-compact operator is what converts
	the finite-dimensional algebra into the infinite-dimensional Fredholm
	similarity. The logical direction is therefore
	\[
	\begin{gathered}
	\text{finite exact similarity and Gramian gain}
	\;\longrightarrow\;\text{compatible finite sections},\\[2pt]
	\text{compatible finite sections}
	\;\longrightarrow\;\text{weighted Fredholm limit}.
	\end{gathered}
	\]
	
	There are two different Gramian operators in the paper, and keeping them
	separate is essential. The \emph{positive column Gramian} is formed as
	the product of the synthesis operator and its adjoint on the unweighted
	pivot space. It is the direct infinite-dimensional counterpart of the
	finite matrices used to write the gains in Gramian form. The
	\emph{generalized Gramian} appearing in the abstract spectral-backstepping
	framework is a different, generally nonsymmetric operator. We identify
	that operator in the KS model and derive its Sylvester identity.
	The two objects are attached to the same spectral transformation and
	feedback, but they play different roles and must not be conflated.
	
	\subsection{What the main results establish}
	
	Theorem~\ref{thm:assembled} states the main result in physical variables. Three
	supporting theorems account for it. The first, Theorem~\ref{thm:main}, establishes the weighted isomorphism properties
	for the KS resolvent-column map and proves exact closed-loop
	similarity with the prescribed target generator. In particular, it proves
	that the feedback is bounded on the energy space and that the closed-loop
	semigroup is analytic and exponentially stable. Importantly, the weighted
	Fredholm properties and the completeness condition required in the abstract
	argument are verified directly for this plant; they are not additional
	assumptions of the KS stabilization theorem.
	
	The second, Theorem~\ref{thm:feedback}, gives an explicit formula for the feedback
	coefficients and identifies their leading physical effect. The boundary
	condition can be interpreted as a spring of stiffness $d/2$ acting on the boundary slope, supplemented by a spectral correction. The spring creates the desired second-order diffusion shift, while
	the correction places the finitely many unstable poles and compensates
	the residual shifts of the stable modes so that the similarity is exact.
	
	The third, Theorem~\ref{thm:physical}, identifies the spatial integral kernel of the synthesis
	operator. It also distinguishes that kernel from the kernel of the
	normalized second-kind Fredholm operator. This makes precise how the
	Gramian construction produces a Fredholm transformation in physical
	variables, rather than merely an abstract change of coordinates.
	
	Finally, we prove a finite-to-infinite convergence theorem. The finite
	column maps converge in Hilbert--Schmidt norm, the finite positive
	Gramians converge in trace norm, and the normalized finite Fredholm maps
	and their inverses converge in operator norm. The finite feedbacks
	converge in the dual of the energy space, and the corresponding Galerkin
	closed-loop trajectories converge uniformly for all nonnegative times.
	
	\subsection{Relation to existing work}
	
	Boundary stabilization and structural assignment for parabolic systems go
	back to Lasiecka and Triggiani
	\cite{LasieckaTriggiani1983,LasieckaTriggiani2000}; spectral boundary
	feedbacks of Gramian type are developed in
	\cite{Munteanu2016IJC,Munteanu2019}. Backstepping and Fredholm
	transformations are treated in
	\cite{KrsticSmyshlyaev2008,SmyshlyaevGuoKrstic2009,CoronLu2014,CoronLu2015,
		GagnonLissyMarx2021,GagnonHayatXiangZhang2022}; see
	\cite{VazquezEtAl2026} for a survey.

		The plant \eqref{eq:pde} is a linearized KS equation. Liu and Krstic \cite{LiuKrstic2001} established nonlinear boundary
		stabilization of the KS equation for anti-diffusion coefficients below $4\pi^2$.
		For the linear equation, Cerpa \cite{Cerpa2010} identified a countable set of
		anti-diffusion coefficients at which a single boundary input loses null
		controllability. Two suitably chosen controls at the same end remove this
		restriction \cite{Cerpa2010,CerpaGuzmanMercado2017}, with an earlier result
		without anti-diffusion in \cite{LinGuo2002}. In the hinged configuration with one
		curvature input, which is the configuration of \eqref{eq:pde} with the actuated
		end mirrored, Coron and L\"u \cite{CoronLu2015} achieved local rapid stabilization
		of the KS equation by a Fredholm transformation. Their result holds for
		anti-diffusion coefficients outside the set $\{\pi^2(j^2+k^2):j\ne k\}$, at which
		the linearized plant is not approximately controllable. The same set is excluded
		in the present paper. With a second boundary input used for a pre-feedback,
		Bhan, Krstic and Shi \cite{BhanKrsticShi2026} remove this restriction, allow the
		anti-diffusion coefficient to vary in space, and obtain local rapid stabilization
		of the nonlinear KS equation. Their result covers a larger class of plants than the
		present paper and requires two inputs. The present paper does not add to the
		stabilization results for the KS equation; it develops the method of
		Section~\ref{subsec:program} on this plant.

		The closest abstract work is Gagnon and Zhang
	\cite{GagnonZhang2026}. Their framework establishes a general relationship
	between spectral assignability, generalized backstepping and generalized
	Gramian feedback. The present paper does not claim that this abstract
	equivalence, or the use of infinite Cauchy matrices, is new. Our emphasis
	is different: we start from exact finite-dimensional Gramian pole
	placement and establish convergence of the finite gains and normalized
	transformations in weighted energy spaces for a target whose displacement
	from the open-loop spectrum grows quadratically. This unbounded spectral
	displacement corresponds precisely to the added second-order differential
	term in the target operator.
	
	The apparent growth of the boundary coefficients in the $L^2$ modal
	coordinates does not, by itself, settle the coefficient condition (H5)
	in \cite{GagnonZhang2026}. In the alternative pivot
	$H^{-1}(0,1)=D(A_0^{-1/4})$, with $A_0=\partial_x^4$ under hinged
	boundary conditions, the normalized coefficients are
	$b_n/(n\pi)=(c/\pi)(-1)^n$, and hence are bounded above and below.
	However, changing the pivot also changes the feedback dual space: the
	$H^{-1}$ normalization of the control coefficients does not by itself
	verify the required feedback regularity. Moreover, independently of this
	pivot issue, the target-spectrum displacement in our construction is
	unbounded. Section~\ref{sec:comparison} gives the detailed comparison,
	including the corresponding dual-space calculation and the dictionary
	between the two generalized-Gramian formulations.
	
	\subsection{Organization of the paper}

Section~\ref{sec:model} introduces the KS plant, its target
spectrum, the resolvent columns, and the extrapolation space needed for the
boundary actuator. Section~\ref{sec:main} states the main result. Section~\ref{sec:finite} then gives the exact
finite-dimensional pole-placement and Gramian construction; this is the
algebraic starting point of the method. Section~\ref{sec:weights}
introduces the energy weights and normalized column maps, while
Section~\ref{sec:fredholm} explains how compactness and completeness
produce the required isomorphisms. Section~\ref{sec:limit} proves
finite-to-infinite convergence, and Section~\ref{sec:infinite}
identifies the limiting Gramian feedback and closed-loop similarity.
Only after these steps, Section~\ref{sec:main-results} verifies the
model-specific estimates and proves the supporting theorems, including the
explicit feedback and physical-kernel formulas, and then the main result.
Section~\ref{sec:architecture} then summarizes the distinct roles of the
finite Gramian, the positive infinite Gramian, the Fredholm map, and the
generalized Gramian. The final sections compare the method with
Gagnon--Zhang, discuss possible extensions to other differential orders,
and collect the conclusions and open problems.

	\subsection{Conventions}
	
	Throughout the paper, the index $n$ denotes a positive integer. We use $H=\ell^2(\mathbb N)$ with
	$\langle u,v\rangle=\sum_nu_n\overline{v_n}$ (linear in the first slot);
	$e_k$ is the standard basis, $c_{00}$ the finitely supported sequences,
	and $P_M$ the coordinate projection onto
	$E_M=\operatorname{span}\{e_1,\ldots,e_M\}$. We write $\mathcal S_p$
	for the Schatten class of order $p$; in particular, $\mathcal S_2$ is
	the Hilbert--Schmidt class and $\mathcal S_1$ is the trace class.

	\section{The \texorpdfstring{KS}{KS} model: realizing the Gramian--Fredholm construction}
	\label{sec:model}
	
	\subsection{The boundary-controlled plant and its target}
	
	We consider the plant \eqref{eq:pde} with $a\ge0$, $\mu\ge0$, $\kappa>0$, $a\ne\pi^2(n^2+m^2)$ for all $n\ne m$, and $\mu\ne\pi^4n^4-a\pi^2n^2$ for all $n$. The coefficient $a$ is the anti-diffusion coefficient. Let
	$\phi_n(x)=\sqrt2\sin(n\pi x),\ n\geq1$. Four integrations by parts give
	\[
	\int_0^1y_{xxxx}\phi_n
	=-\kappa u\,\phi_n'(1)+(n\pi)^4y_n,
	\qquad y_n=\langle y,\phi_n\rangle.
	\]
	Two integrations by parts give $\int_0^1y_{xx}\phi_n=-(n\pi)^2y_n$, with no boundary term, because $y$ and $\phi_n$ vanish at both ends.
	Consequently the modal system is
	\begin{equation}\label{eq:diag}
	\dot y_n=-\lambda_ny_n+b_nu,\qquad
	\lambda_n=\pi^4n^4{{}-a\pi^2n^2}-\mu,\qquad b_n=c\,n(-1)^n,\qquad
	c=\kappa\sqrt2\,\pi,\ n\geq 1.
	\end{equation}
	Since $\lambda_n-\lambda_m=\pi^2(n^2-m^2)\bigl(\pi^2(n^2+m^2)-a\bigr)$, the condition on $a$ is equivalent to $\lambda_n\ne\lambda_m$ for $n\ne m$, and the condition on $\mu$ is equivalent to $\lambda_n\ne0$ for all $n$.
	We use $A=-D$, $D=\operatorname{diag}(\lambda_n)$, and $B=(b_n)_{n\ge1}$.
	Set $J=\operatorname{diag}(1/n)$ and $S=\operatorname{diag}((-1)^n)$.
	The energy spaces are
	\[
	Z=\left\{z:\sum_{n\ge1}n^2|z_n|^2<\infty\right\}\simeq H_0^1(0,1),
	\qquad
	X=\left\{y:\sum_{n\ge1}n^4|y_n|^2<\infty\right\}
	\simeq H^2(0,1)\cap H_0^1(0,1).
	\]
	The norms are the displayed weighted sequence norms; in particular
	$\|y\|_X=\pi^{-2}\|y_{xx}\|_{L^2}$. On $X$, the open-loop
	operator $A=-D$ is the part in $X$ of the hinged realization of $-\partial_x^4-a\partial_x^2+\mu$, with
	$\Dom_X(A)=\{y\in X:(\lambda_n y_n)_{n\ge1}\in X\}$.
	On $Z$ we use the summation functional
	$\ell(z):=\sum_{n\ge1}z_n$, which is well-defined and bounded because
	\[
	|\ell(z)|\le\left(\sum_{n\ge1}n^{-2}\right)^{1/2}
	\left(\sum_{n\ge1}n^2|z_n|^2\right)^{1/2}.
	\]
	Fix
\[
\omega>\max\{0,\sup_{n\ge1}(-\lambda_n)\},
\qquad R(\omega,A):=(\omega-A)^{-1}.
\]
The extrapolation space $X_{-1}$ associated with $A=-D$ is the completion
of $X$ in the norm
\[
\|f\|_{X_{-1}}:=\|R(\omega,A)f\|_X,
\qquad
\|f\|_{X_{-1}}^2
=\sum_{n\ge1}\frac{n^4|f_n|^2}{(\omega+\lambda_n)^2}
\quad(f\in c_{00}).
\]
The operator $A_{-1}:X\to X_{-1}$ is the continuous extension of $A$
from its domain in $X$. Since $\lambda_n\asymp n^4$, the displayed
norm is equivalent to $\sum_n n^{-4}|f_n|^2$; hence $X_{-1}$ is the
$L^2$-pivot dual $X'$ in these modal coordinates. The boundary moment
control is represented by $B=(b_n)_{n\ge1}$, because
\[
\sum_{n\ge1}n^{-4}|b_n|^2
=c^2\sum_{n\ge1}n^{-2}<\infty.
\]
Equivalently, on smooth test functions its action is
\[
\langle Bu,\varphi\rangle_{X_{-1},X}
=\kappa u\,\overline{\varphi'(1)},\qquad \varphi\in X.
\]
The trace is continuous on $H^2(0,1)$, so this pairing indeed defines
a continuous functional on $X$.
	For general
	closed-loop states no classical trace of $y_{xx}(1)$ is assumed; the
	boundary identity is first understood on smooth states and then through
	the modal feedback functional.
	
	The feedback constructed below is not merely a pole-placement device. Its leading term is a spring at the hinged end $x=1$. More precisely, the target operator is the differential operator
	\begin{equation}\label{eq:target-pde}
	z_t=-z_{\xi\xi\xi\xi}+{(d-a)}\,z_{\xi\xi}+\mu z
	+\sum_{j\le N_0}\delta_j\langle z,\phi_j\rangle\phi_j,
	\qquad d>0,
	\end{equation}
	with the explicit hinged boundary conditions $z(t,0)=z(t,1)=z_{\xi\xi}(t,0)=z_{\xi\xi}(t,1)=0$, where the finite-rank terms correct the unstable head modes and
	$\delta_j=\gamma_j+\lambda_j+d\pi^2j^2$. We realize this target
	operator on $Z=H_0^1(0,1)$; more precisely, its diagonal realization is
	$\Gamma=\operatorname{diag}(\gamma_n)$ with
	$\Dom_Z(\Gamma)=\{z\in Z:(\gamma_nz_n)_{n\ge1}\in Z\}$.
	The closed-loop plant is realized on $X=H^2(0,1)\cap H_0^1(0,1)$.
	Its tail eigenvalues are
	\begin{equation}\label{eq:target-poles}
	\gamma_k=-\lambda_k-d\pi^2k^2,\qquad k>N_0.
	\end{equation}
	Thus the target differs from the plant by the unbounded differential perturbation
	$d\partial_{\xi}^2$ (and a finite-rank head correction), not by a bounded operator. This is the essential distinction from the bounded-shift setting of the classical Fredholm spectral-assignability results.
	
	Let $N_0=\#\{n:\lambda_n<0\}$. Since $\lambda_n=\pi^2n^2(\pi^2n^2-a)-\mu$ is a convex quadratic function of $n^2$ that is nonpositive at $n^2=0$, the inequality $\lambda_n<0$ holds exactly for $n\le N_0$, so that precisely the first $N_0$ open-loop modes are unstable, and $\pi^2k^2>a$ for every $k>N_0$. Choose pairwise distinct head poles
	$\gamma_1,\ldots,\gamma_{N_0}<0$, none equal to $-\lambda_n$. For $k>N_0$ use \eqref{eq:target-poles}. Define
	\begin{equation}\label{eq:Sigma-plus}
	\Sigma_+:=\left(
	\left\{\frac{\lambda_n-\lambda_k}{\pi^2k^2}:
	n>k>N_0\right\}
	\cup
	\left\{\frac{-\lambda_k-\gamma_j}{\pi^2k^2}:
	k>N_0,\ j\le N_0\right\}
	\right)\cap(0,\infty).
	\end{equation}
	A parameter $d>0$ is called admissible if $d\notin\Sigma_+$.

\medskip
For each prescribed pole $\gamma_k$, the corresponding \emph{resolvent
column} is the sequence $v_k=((v_k)_n)_{n\ge1}$ defined by
\begin{equation}\label{eq:columns}
(v_k)_n:=\frac{b_n}{\lambda_n+\gamma_k},\qquad n\ge1.
\end{equation}
Thus $v_k$ is a state-space vector, not a scalar coefficient: its $n$th
coordinate is the response of the $n$th plant mode to the resolvent at
the target pole $\gamma_k$. Non-resonance makes every coordinate
well-defined. Since $b_n=O(n)$ and $\lambda_n\asymp n^4$, one has
$(v_k)_n=O(n^{-3})$ for each fixed $k$. In particular,
$v_k\in\ell^2$. These are precisely the
columns used in the finite pole-placement matrices and, in the limit,
in the synthesis operator.

\section{Main result}\label{sec:main}

The feedback acts through the boundary moment, $y_{xx}(t,1)=\kappa u(t)$ with $u=Cy$ and $C\in X^*$. The closed-loop operator is
\begin{equation}\label{eq:Acl-def}
A_{\rm cl}y=A_{-1}y+BCy,\qquad
\Dom(A_{\rm cl})=\{y\in X:\ A_{-1}y+BCy\in X\}.
\end{equation}
For $M\ge1$, the finite pole-placement matrices and vectors are
\begin{equation}\label{eq:finite-def}
V_M=\Bigl[\dfrac{b_n}{\lambda_n+\gamma_k}\Bigr]_{n,k\le M},\qquad
g_M=V_M\bone_M,\qquad W_M=V_MV_M^*,
\end{equation}
where $\bone_M=(1,\ldots,1)^\top\in\mathbb R^M$. A function in $L^2(0,1)$ is identified with the sequence of its sine coefficients. The main result of the paper is the following.

\begin{theorem}[A boundary feedback replaces the plant by a target with added diffusion]\label{thm:assembled}
Consider the plant \eqref{eq:pde} with $a\ge0$, $\mu\ge0$, $\kappa>0$, $a\ne\pi^2(n^2+m^2)$ for all $n\ne m$, and $\mu\ne\pi^4n^4-a\pi^2n^2$ for all $n$. Let $\gamma_1,\ldots,\gamma_{N_0}<0$ be pairwise distinct with $\gamma_j\ne-\lambda_n$ for all $n$, let $d\in(0,\infty)\setminus\Sigma_+$, and let $\gamma_k=-\lambda_k-d\pi^2k^2$ for $k>N_0$. Under the feedback law
\begin{equation}\label{eq:law}
y_{xx}(t,1)=\sum_{n\ge1}k_n\langle y(t),\phi_n\rangle,\qquad
k_n=\dfrac{(-1)^n(\gamma_n+\lambda_n)}{\sqrt2\,\pi\,n}
\prod_{\substack{m\ge1\\ m\ne n}}\dfrac{\lambda_n+\gamma_m}{\lambda_n-\lambda_m},
\end{equation}
the following hold.
\begin{itemize}
\item[i)] \emph{Fredholm transformation and target.} The operator $A_{\rm cl}$ generates an analytic semigroup on $H^2(0,1)\cap H_0^1(0,1)$. For every $y_0\in H^2(0,1)\cap H_0^1(0,1)$, the solution $y(t)=e^{tA_{\rm cl}}y_0$ is
\begin{equation}\label{eq:transf}
y(t,x)=\int_0^1G(x,\xi)\,z(t,\xi)\,d\xi,\qquad
G(x,\xi)=\sum_{k\ge1}g_k(x)\phi_k(\xi),
\end{equation}
where $z$ is the solution in $H_0^1(0,1)$ of the target system
\begin{subequations}\label{eq:target-main}
\begin{eqnarray}
z_t&=&-z_{\xi\xi\xi\xi}+{(d-a)}\,z_{\xi\xi}+\mu z+\sum_{j\le N_0}\delta_j\langle z,\phi_j\rangle\phi_j, \label{eq:target-main-a}\\
0&=&z(t,0)=z(t,1)=z_{\xi\xi}(t,0)=z_{\xi\xi}(t,1), \label{eq:target-main-b}
\end{eqnarray}
\end{subequations}
and $g_k$ is the unique solution of
\begin{subequations}\label{eq:gk-main}
\begin{eqnarray}
0&=&g_k''''{{}+a\,g_k''}+(\gamma_k-\mu)g_k, \label{eq:gk-main-a}\\
0&=&g_k(0)=g_k(1)=g_k''(0),\qquad g_k''(1)=\kappa. \label{eq:gk-main-b}
\end{eqnarray}
\end{subequations}
The operator $T$ with kernel $G$ is an isomorphism from $H_0^1(0,1)$ onto $H^2(0,1)\cap H_0^1(0,1)$. It factors as
\begin{equation}\label{eq:fredholm-factor}
T=\pi\,\Lambda^{-2}\,(I+\mathcal K)\,D_\rho^{-1}S\,\Lambda ,
\end{equation}
where $\mathcal K$ is a Hilbert--Schmidt operator on $L^2(0,1)$ and the second-kind Fredholm operator $I+\mathcal K$ is boundedly invertible on $L^2(0,1)$.
\item[ii)] \emph{Stability.} For all $t\ge0$,
\begin{equation}\label{eq:decay-main}
\|y_{xx}(t)\|_{L^2}\le K\,e^{-\nu t}\,\|y_{0,xx}\|_{L^2}.
\end{equation}
\item[iii)] \emph{Forms of the feedback.} The matrices $W_M$ are positive definite, and the right side of \eqref{eq:law} is a bounded functional of $y(t)\in H^2(0,1)\cap H_0^1(0,1)$. The feedback law \eqref{eq:law} has the following four equivalent forms:
\begin{subequations}\label{eq:forms}
\begin{eqnarray}
y_{xx}(t,1)&=&-\dfrac d2\,y_x(t,1)+\sum_{n\ge1}r_n\langle y(t),\phi_n\rangle, \label{eq:forms-a}\\
y_{xx}(t,1)&=&\kappa\sum_{k\ge1}\langle z(t),\phi_k\rangle, \label{eq:forms-b}\\
y_{xx}(t,1)&=&\kappa\,\bigl\langle W^{-1}y(t),g\bigr\rangle, \label{eq:forms-c}\\
y_{xx}(t,1)&=&\kappa\lim_{M\to\infty}K_MP_My(t), \label{eq:forms-d}
\end{eqnarray}
\end{subequations}
with $r_n=-\dfrac{d^2}{4\sqrt2}(-1)^n+O\!\left(\dfrac1n\right)$ and with the limit in \eqref{eq:forms-d} taken in the dual of $H^2(0,1)\cap H_0^1(0,1)$,
\end{itemize}
where
$\delta_j=\gamma_j+\lambda_j+d\pi^2j^2$,
$\Lambda$, $S$ and $D_\rho$ are the operators on $L^2(0,1)$ with $\Lambda\phi_n=n\pi\,\phi_n$, $S\phi_n=(-1)^n\phi_n$, $D_\rho\phi_n=\phi_n$ for $n\le N_0$ and $D_\rho\phi_n=\rho\,\phi_n$ for $n>N_0$, $\rho=-\dfrac{d\pi}{\sqrt2\,\kappa}$,
$K=\|T\|_{\mathcal L(Z,X)}\|T^{-1}\|_{\mathcal L(X,Z)}$,
\begin{equation}\label{eq:nu-main}
\nu=\min\Bigl\{\lambda_{N_0+1}+d\pi^2(N_0+1)^2,\ \min_{1\le j\le N_0}(-\gamma_j)\Bigr\},
\end{equation}
with the second term absent if $N_0=0$,
$r_n=k_n+\dfrac{d\pi}{\sqrt2}(-1)^nn$,
$W=TT^*$, $g=\sum_{k\ge1}g_k$, and $K_M=g_M^*W_M^{-1}$.
\end{theorem}

Theorem~\ref{thm:assembled} is proved in Section~\ref{subsec:proof-main}, from Theorems~\ref{thm:main}, \ref{thm:feedback} and \ref{thm:physical}.

\medskip
\noindent\textbf{Road map of the construction.} With the model, target poles, and resolvent columns now fixed, we first solve the finite-dimensional pole-placement problem exactly. The weighted and Fredholm arguments are introduced only after this algebraic starting point is visible.

\section{Finite-dimensional Gramian pole placement}\label{sec:finite}
	
	This section is the algebraic starting point of the paper, not just a
	Galerkin warm-up for the infinite-dimensional analysis. We first construct
	an exact similarity at each dimension $M$ and express its gain through a
	positive finite Gramian. We then show that these finite objects are
	compatible under the passage $M\mapsto M+1$. Only after this exact,
	recursive construction is established do we ask which parts survive as
	$M\to\infty$ and in which topology. The later Fredholm transformation
	will be obtained by normalizing these same finite spectral maps.
	
	\subsection{Data and finite objects}
	
	Throughout, $D=\operatorname{diag}(\lambda_n)$ with $\lambda_n\in\mathbb R$ pairwise distinct, $\lambda_n\to+\infty$,
	$A=-D$; $b_n\ne0$; the target poles are real, pairwise distinct and non-resonant:
	\begin{equation}\label{eq:standing}
	\gamma_k\in\mathbb R,\ \gamma_k\ne\gamma_l\ (k\ne l),\qquad\lambda_n+\gamma_k\ne0\ \ \forall n,k,\qquad\gamma_k\le-\nu<0 .
	\end{equation}
	For these generic diagonal data, write $v_k=((b_n/(\lambda_n+\gamma_k))_{n\ge1})$
	for the corresponding resolvent column. Thus, coordinatewise,
	$(\lambda_n+\gamma_k)(v_k)_n=b_n$. In the KS application
	these are exactly the vectors already defined in \eqref{eq:columns}.
	The finite matrices below are formed from their coordinate truncations;
	no infinite-dimensional summability is needed for this finite algebra.
	For $M\ge1$ put
	\[
	\begin{gathered}
	A_M=-\operatorname{diag}(\lambda_1,\dots,\lambda_M),\quad B_M=(b_1,\dots,b_M)^\top,\quad
	\Gamma_M=\operatorname{diag}(\gamma_1,\dots,\gamma_M),\\
	V_M=\Bigl[\tfrac{b_n}{\lambda_n+\gamma_k}\Bigr]_{n,k\le M},
	\end{gathered}
	\]
	\[
	\begin{gathered}W_M=V_MV_M^*=\sum_{k\le M}v_k^{(M)}v_k^{(M)*},\\ g_M=V_M\bone_M=\sum_{k\le M}v_k^{(M)},\end{gathered}
	\]
	where $v_k^{(M)}=P_Mv_k$ is the $k$th column of $V_M$.
	
		The first step is finite-dimensional and completely explicit. The
	resolvent columns form a Cauchy-type matrix; the next proposition shows
	that this matrix is invertible and that its Gramian gives exactly the
	same gain as direct pole placement.

\begin{proposition}[Exact finite pole placement]\label{prop:finite} We have
		\begin{itemize}
			\item[a)] $A_MV_M+B_M\bone_M^*=V_M\Gamma_M$.
			\item[b)] $V_M$ is invertible for every $M$.
			\item[c)] $W_M>0$, and the gain $K_M:=g_M^*W_M^{-1}$ equals $\bone_M^*V_M^{-1}$ and satisfies
			$A_M+B_MK_M=V_M\Gamma_MV_M^{-1}$. In particular the closed-loop spectrum is exactly $\{\gamma_1,\dots,\gamma_M\}$.
			\item[d)] (One-step update.) Write $V_{M+1}=\begin{pmatrix}V_M&r_M\\ t_M^*&\alpha_M\end{pmatrix}$, $\sigma_M=\alpha_M-t_M^*V_M^{-1}r_M$,
			$\vartheta_M=\bone_M^*V_M^{-1}r_M$. Then $\sigma_M\ne0$ and
			\[
			K_{M+1}=\Bigl[\,K_M+\frac{\vartheta_M-1}{\sigma_M}\,t_M^*V_M^{-1},\ \ \frac{1-\vartheta_M}{\sigma_M}\Bigr].
			\]
		\end{itemize}
	\end{proposition}
	
	\begin{proof}
		(a) The $(n,k)$ entry of the left side is $-\lambda_n\frac{b_n}{\lambda_n+\gamma_k}+b_n=\frac{b_n\gamma_k}{\lambda_n+\gamma_k}=(V_M)_{nk}\gamma_k$,
		which is the $(n,k)$ entry of $V_M\Gamma_M$.
		
		(b) Let $\xi\in\mathbb C^M$ with $\xi^\top V_M=0$, i.e.\ $\sum_n\xi_nb_n/(\lambda_n+\gamma_k)=0$ for $k=1,\dots,M$. The rational function
		$R(z)=\sum_{n\le M}\beta_n/(\lambda_n+z)$, $\beta_n=\xi_nb_n$, equals $p(z)/\prod_n(\lambda_n+z)$ with $\deg p\le M-1$.
		It vanishes at the $M$ distinct points $\gamma_k$, so $p\equiv0$, hence $R\equiv0$; the residue of $R$ at $-\lambda_n$ is $\beta_n$, so $\beta_n=0$
		and $\xi_n=0$ because $b_n\ne0$. Thus $V_M$ is invertible. (This is the classical Cauchy-matrix argument; its infinite-dimensional
		analogue is Lemma~\ref{lem:complete}.)
		
		(c) $W_M=V_MV_M^*$ is positive definite since $V_M$ is invertible. Then
		$g_M^*W_M^{-1}=\bone_M^*V_M^*(V_M^*)^{-1}V_M^{-1}=\bone_M^*V_M^{-1}$. Multiplying (a) on the right by $V_M^{-1}$ gives
		$A_M+B_M\bone_M^*V_M^{-1}=V_M\Gamma_MV_M^{-1}$, i.e.\ $A_M+B_MK_M=V_M\Gamma_MV_M^{-1}$; similar matrices have the same spectrum.
		
		(d) The upper-left block of $V_{M+1}$ is $V_M$ because the entries $b_n/(\lambda_n+\gamma_k)$ do not depend on $M$. $V_{M+1}$ is invertible by (b),
		and the Schur complement $\sigma_M$ of $V_M$ in $V_{M+1}$ is nonzero (otherwise $V_{M+1}$ would be singular). The block inverse is
		\[
		V_{M+1}^{-1}=\begin{pmatrix}V_M^{-1}+V_M^{-1}r_M\sigma_M^{-1}t_M^*V_M^{-1}&-V_M^{-1}r_M\sigma_M^{-1}\\-\sigma_M^{-1}t_M^*V_M^{-1}&\sigma_M^{-1}\end{pmatrix}.
		\]
		Multiplying on the left by $(\bone_M^*,\,1)$: the first block is $K_M+\vartheta_M\sigma_M^{-1}t_M^*V_M^{-1}-\sigma_M^{-1}t_M^*V_M^{-1}$ and the last entry
		is $-\vartheta_M\sigma_M^{-1}+\sigma_M^{-1}$, which is the stated formula.
	\end{proof}
	
	\begin{remark}[Why the Gramian form]
		The identity $K_M=g_M^*W_M^{-1}$ expresses the pole-placement gain as a Gramian feedback with the \emph{resolvent-column Gramian} $W_M=\sum_kv_kv_k^*$.
		If one instead used the unprojected sum $\sum_{k\le M}v_kv_k^*$ on $\ell^2$, it would have rank $\le M$ and no inverse; the meaningful object is
		$W_M$ on $E_M$. This rank obstruction is the finite-dimensional shadow of the compactness of $W$ in the limit.
	\end{remark}
	
	\begin{remark}[The finite construction already contains the transformation]
		For each $M$, the map $V_M$ sends the coordinate basis associated with the
		assigned poles to the corresponding closed-loop eigenvectors, and the
		identity $A_M+B_MK_M=V_M\Gamma_MV_M^{-1}$ is an exact finite-dimensional
		similarity. The Gramian formula $K_M=g_M^*W_M^{-1}$ does not define a second
		feedback; it is the quadratic, Gramian representation of precisely the
		same gain. The Schur-complement update in Proposition~\ref{prop:finite}
		shows that this structure is built successively as each new pole is added.
		The infinite Fredholm map will retain this finite-dimensional origin,
		but its bounded invertibility becomes visible only after weighted
		normalization. In particular, no inverse of the limiting compact Gramian
		is obtained by simply passing to the limit in $W_M^{-1}$.
	\end{remark}
	
	\subsection{What should converge}
	
	As $M\to\infty$ three sequences are natural: the coordinate matrices $V_M$, the Gramians $W_M$ and the gains $K_M$. The questions are:
	in which topology do they converge, is the limit of the inverses the inverse of the limit, and what is the limit gain? Sections~\ref{sec:weights}--\ref{sec:limit}
	answer these. In short: $V_M\to T$ in $\cS_2$ and $W_M\to W$ in $\cS_1$, but
	the inverses, when extended by zero on $E_M^\perp$, do \emph{not}
	converge in operator norm. More precisely, neither $V_M^{-1}P_M$ nor
	$W_M^{-1}P_M$ has an operator-norm limit on $H$; this is proved in
	Proposition~\ref{prop:noconv}. The limit of the finite Gramian construction
	is therefore not obtained by inverting the compact pivot-space Gramian.
	The finite-dimensional construction remains the source of the limit, but
	its correct infinite realization is not the raw inverse-Gramian formula.
	Instead, the Sobolev weights renormalize the very same column maps: the
	normalized finite sections are finite sections of an identity-plus-compact
	Fredholm operator, and their inverses do converge. This is the precise
	point at which the Gramian construction turns into a Fredholm transformation.

	\section{Weighted normalization: the Fredholm transformation}\label{sec:weights}
	
	\subsection{Weights and spaces}\label{subsec:spaces}
	
	Let $J=\operatorname{diag}(j_n)$ with $j_n>0$, $j_n\to0$ and $\sum_nj_n^2<\infty$ (i.e.\ $J\in\cS_2$), and $S=\operatorname{diag}(s_n)$, $s_n\in\{\pm1\}$ (so $S=S^*=S^{-1}$).
	Define Hilbert spaces and unitary coordinate maps
	\[
	\begin{gathered}Z=\Ran J,\ \ \|z\|_Z=\|J^{-1}z\|;\qquad X=\Ran J^2,\ \ \|y\|_X=\|J^{-2}y\|;\\ U_Zz=J^{-1}Sz,\qquad U_Xy=J^{-2}y .\end{gathered}
	\]
	$U_Z:Z\to H$ and $U_X:X\to H$ are unitary. Moreover $X\subset Z\subset H$ with compact embeddings (they are multiplication by $J$, a compact operator), and $c_{00}$ is dense in all three. For the KS model of Section~\ref{sec:model}, these abstract spaces reduce to the concrete ones already introduced there by taking $j_n=1/n$ and $s_n=(-1)^n$. The statements below are written for general weights; the model-specific values are substituted in Proposition~\ref{prop:verify}.
	
	\begin{lemma}\label{lem:ell}
		The summation functional $\ell(z)=\sum_kz_k$ is bounded on $Z$, with $\|\ell\|_{Z^*}=\bigl(\sum_nj_n^2\bigr)^{1/2}$; and $\|\ell-\ell_M\|_{Z^*}=\bigl(\sum_{n>M}j_n^2\bigr)^{1/2}$ where $\ell_M(z)=\sum_{k\le M}z_k$.
	\end{lemma}
	\begin{proof}
		For $z\in Z$, $\ell(z)=\sum_nj_n(J^{-1}z)_n$, so $|\ell(z)|\le\|J\|_{\cS_2}\|z\|_Z$ by Cauchy--Schwarz, with equality for $J^{-1}z\parallel(j_n)$. The same computation applies to $\ell-\ell_M=\sum_{n>M}$.
	\end{proof}
	
	Thus $J\in\cS_2$ is \emph{exactly} the condition that the summation functional (which will define the feedback) is bounded on $Z$.
	
	For a general diagonal model, the same extrapolation construction is
used: $X_{-1}$ is the completion of $X$ in the norm
$\|R(\omega,A)f\|_X$, and $A_{-1}:X\to X_{-1}$ is the continuous
extension of $A$. In the KS model, these objects were defined
explicitly in Section~\ref{sec:model}. For the abstract weights
$J=\operatorname{diag}(j_n)$, the modal norm is
\[
\|f\|_{X_{-1}}^2
=\sum_n\frac{j_n^{-4}|f_n|^2}{(\omega+\lambda_n)^2}.
\]

	For the abstract results below, the column regularity condition is
	\begin{itemize}[leftmargin=*]
		\item[\textup{(A3)}] $v_k\in X$ for every $k$.
	\end{itemize}
	This condition is not imposed on the main KS problem: it is checked directly in Proposition~\ref{prop:verify}.
	For the abstract construction, define $B=(\gamma_1-A_{-1})v_1\in X_{-1}$;
	the coordinate formula for the columns then gives, for every $k$,
	\begin{equation}\label{eq:resolvent-id}
	A_{-1}v_k+B=\gamma_kv_k .
	\end{equation}
	For the KS model, this is the same boundary control vector
	$B=(b_n)$ already identified in Section~\ref{sec:model}.
	
	\subsection{The scaling exponent}
	
		Before proving the Fredholm property, we determine the weights suggested
	by the diagonal size of each resolvent column. This scaling calculation
	identifies the natural energy spaces; the compactness and injectivity
	needed for invertibility are proved separately below.

\begin{proposition}[Scaling exponent]\label{prop:scaling}
		Let $\lambda_n={a_0}n^\alpha(1+o(1))$ and
		$b_n=\kappa b_0\epsilon_nn^\beta(1+o(1))$, where
		${a_0},b_0,\kappa>0$, $\alpha>1$, and $\epsilon_n\in\{-1,1\}$.
		Suppose the tail target poles have the form
		\[
		\gamma_k=-\lambda_k-\vartheta k^\sigma,
		\qquad \vartheta>0,\quad \sigma>0,
		\]
		where the shift amplitude $\vartheta$ is independent of the actuator
		gain $\kappa$. Put $s=\sigma-\beta$, $j_n=n^{-s}$ and
		$s_n=\epsilon_n$. Then
		\begin{itemize}
			\item[a)] $(v_k)_k=-\dfrac{\kappa b_0}{\vartheta}s_kj_k(1+o(1))$;
			\item[b)] $J=\operatorname{diag}(j_n)\in\mathcal S_2$ exactly when $s>\frac12$;
			\item[c)] $B\in X_{-1}$ exactly when
			$2\sigma-\beta-\alpha<-\frac12$.
		\end{itemize}
		For the second-order shift $\sigma=\alpha-2$ (which is positive when
		$\alpha>2$), condition (c) is $s<\frac32$; together with
		(b), the natural window is $\frac12<s<\frac32$.
	\end{proposition}
	\begin{proof}
		(a) Since $\lambda_k+\gamma_k=-\vartheta k^\sigma$,
		\[
		(v_k)_k=\frac{b_k}{\lambda_k+\gamma_k}
		=-\frac{\kappa b_0}{\vartheta}\epsilon_k k^{\beta-\sigma}(1+o(1))
		=-\frac{\kappa b_0}{\vartheta}s_kj_k(1+o(1)).
		\]
		(b) $\sum_nj_n^2=\sum_nn^{-2s}<\infty$ if and only if $s>1/2$.
		(c) Since $X=\operatorname{Ran}J^2$, the extrapolation norm satisfies
		\[
		\|f\|_{X_{-1}}^2\asymp
		\sum_n\frac{j_n^{-4}|f_n|^2}{(\omega+\lambda_n)^2},\qquad
		\omega>\max\{0,\sup_n(-\lambda_n)\}.
		\]
		Consequently
		\[
		\|B\|_{X_{-1}}^2\asymp
		\sum_n n^{4s+2\beta-2\alpha},
		\]
		which is finite exactly when $4s+2\beta-2\alpha<-1$, equivalently
		$2\sigma-\beta-\alpha<-1/2$. For each fixed $k$,
		$(v_k)_n\asymp n^{\beta-\alpha}$ as $n\to\infty$, so the same
		summability condition is also exactly the condition $v_k\in X$ in this
		asymptotic model; in particular, it supplies (A3).
	\end{proof}
	
	Consequently the admissible window is $s>\frac12$ together with $2\sigma-\beta-\alpha<-\frac12$. By part (a), the diagonal entries of the normalized primal map tend to the nonzero constant $-\kappa b_0/\vartheta$; this constant is absorbed into the boundedly invertible diagonal factor in (F$_D$). This explains the choice of weights. For the KS model of Section~\ref{sec:model}: $\alpha=4$, $\beta=1$, $\sigma=2$, hence $s=1$ and $B\in X_{-1}$.
	The asymptotics only guide the weights. The off-diagonal Hilbert--Schmidt estimates in Lemma~\ref{lem:E}, together with completeness and the Fredholm index argument in Proposition~\ref{prop:verify}, prove (A1)--(A2).
	
	\subsection{Normalized coordinate maps and the finite sections}
	
	Let $T_0:c_{00}\to X$, $T_0z=\sum_kz_kv_k$, and define on $c_{00}$
	\[
	\widehat T_{+,0}:=U_XT_0U_Z^{-1},\qquad\text{i.e.}\quad \widehat T_{+,0}e_k=\eta_k:=s_kj_kJ^{-2}v_k,
	\]
	\[
	\widehat T_-q:=\bigl(j_k^{-1}s_k\langle q,v_k\rangle\bigr)_{k\ge1},\qquad q\in H .
	\]
	The coordinates of $\widehat T_-q$ are continuous functionals of $q$ since $v_k\in H$ (by (A3), $v_k\in X\subset H$). Note $\widehat T_-q=(\langle q,\psi_k\rangle)_k$ with $\psi_k=s_kj_k^{-1}v_k$.
	
	The next conditions are the abstract hypotheses used in the supporting theorems. Recall that (A3), the column regularity condition stated above, means exactly that every resolvent column belongs to X. Conditions (A1)--(A3) are not independent restrictions imposed on the KS plant in Theorem~\ref{thm:main}: Proposition~\ref{prop:verify} proves all three for that plant. The extra condition (F$_D$) below is used only for the finite-section convergence theorem, and is verified in the same proposition.
	
	\begin{itemize}[leftmargin=*]
		\item[\textup{(A1)}] \emph{Primal scale isomorphism.} $\widehat T_{+,0}$ extends to a bounded isomorphism $\widehat T_+$ of $H$. Equivalently $T:=U_X^{-1}\widehat T_+U_Z:Z\to X$ is an isomorphism, and $Tz=\sum_kz_kv_k$ (convergent in $X$) for $z\in Z$.
		\item[\textup{(A2)}] \emph{Dual surjectivity.} $\widehat T_-$ maps $H$ into $H$ (hence is bounded by the closed graph theorem) and is onto.
		\item[\textup{(F)}] \emph{Compactness.} $\widehat T_+=I+\cK_+$ with $\cK_+$ compact.
		\item[\textup{(F$_D$)}] \emph{Diagonal-factor compactness.} There is a boundedly
		invertible diagonal operator $D_0$ commuting with every $P_M$ such that
		$\widehat T_+=(I+\cK_+)D_0$, with $\cK_+$ compact. Condition (F) is the
		special case $D_0=I$.
	\end{itemize}
	
	\begin{remark}[Three operators with different roles]\label{rem:three-objects}
		It is useful to distinguish three related, but non-interchangeable,
		operators. First, $T$ is the synthesis operator whose columns are the
		resolvent vectors; on the unweighted pivot space it is Hilbert--Schmidt
		and hence compact. Second, $W=TT^*$ is the positive column Gramian
		generated by these columns; it is compact, and its inverse is unbounded
		on the pivot space, although $W:H\to X$ is an isomorphism when the
		range is equipped with the energy norm. Third,
		$\widehat T_+=U_XTU_Z^{-1}$ is the normalized synthesis map. It is this
		operator, after the diagonal normalization in (F$_D$), that has the
		Fredholm form identity plus a compact remainder and is boundedly
		invertible on the coordinate Hilbert space. Thus the Fredholm operator
		is not the Gramian itself: it is the energy-normalized version of the
		column map from which the Gramian was formed.
	\end{remark}
	
	\begin{remark}[Riesz bases and eigenvectors]\label{rem:riesz}
		(A1) holds iff $(\eta_k)_k$ is a Riesz basis of $H$ (an isomorphism maps the orthonormal basis $(e_k)$ onto a Riesz basis, and conversely a Riesz basis is the image of an orthonormal basis under an isomorphism). Since $\|\eta_k\|=j_k\|v_k\|_X$ is bounded above and below for a Riesz basis, (A1) implies that $\|v_k\|_X\asymp1/j_k$ and that the
		$X$-normalized columns $v_k/\|v_k\|_X$ form a Riesz basis of $X$; conversely, a Riesz basis of normalized columns together with $\|v_k\|_X\asymp1/j_k$ gives (A1). By \eqref{eq:resolvent-id} these will be the closed-loop eigenvectors (Proposition~\ref{prop:gramian-feedback}(iii)). Likewise (A2) with injectivity (Lemma~\ref{lem:adjoint}) says that $(\psi_k)$ is a Riesz basis of $H$.
	\end{remark}
	
	\begin{lemma}[Finite sections are normalized sections]\label{lem:sections}
		Assume (A1) and (F$_D$). Then
		$U_XV_MU_Z^{-1}=\bigl(P_M\widehat T_+P_M\bigr)|_{E_M}$, and the
		extended finite section
		$\widehat T_{+,M}:=(I+P_M\cK_+P_M)D_0$ agrees with this map on
		$E_M$ and with $D_0$ on $E_M^\perp$.
	\end{lemma}
	\begin{proof}
		$V_M=P_MTP_M|_{E_M}$ because $(V_M)_{nk}=(v_k)_n=(Te_k)_n$.
		Since $J,S,D_0$ commute with $P_M$,
		$U_XV_MU_Z^{-1}=P_M\widehat T_+P_M$ on $E_M$.
		Using $\widehat T_+=(I+\cK_+)D_0$, this block is
		$(I+P_M\cK_+P_M)D_0|_{E_M}$. The extension
		$\widehat T_{+,M}=(I+P_M\cK_+P_M)D_0$ is therefore the stated finite
		section and equals $D_0$ on $E_M^\perp$.
	\end{proof}
	
	\subsection{The pivot adjoint and the Hilbert--Schmidt property}
	
	\begin{lemma}\label{lem:adjoint}
		Assume (A1)--(A3). Then:
		\begin{itemize}
			\item[i)] $\operatorname{span}\{v_k\}$ is dense in $H$, and $\widehat T_-$ is an isomorphism of $H$.
			\item[ii)] $T^*q:=(\langle q,v_k\rangle)_k=SJ\widehat T_-q$ defines an isomorphism $T^*:H\to Z$, and $\langle Tz,q\rangle=\langle z,T^*q\rangle$ for $z\in Z$, $q\in H$.
			\item[iii)] $T^*\in\cS_2(H)$; its Hilbert adjoint is a Hilbert--Schmidt operator on $H$ which extends $T|_Z$ (still denoted $T$); in particular $T\in\cS_2(H)$.
		\end{itemize}
	\end{lemma}
	\begin{proof}
		(i) By (A1), $T(c_{00})=U_X^{-1}\widehat T_+(U_Zc_{00})=U_X^{-1}\widehat T_+(c_{00})$ and $\widehat T_+$ is an isomorphism, so $T(c_{00})=\operatorname{span}\{v_k\}$ is dense in $X$; as $X\hookrightarrow H$ continuously with dense range, it is dense in $H$.
		If $\widehat T_-q=0$ then $\langle q,v_k\rangle=0$ for all $k$ (because $j_k^{-1}s_k\ne0$), so $q\perp\operatorname{span}\{v_k\}$ and $q=0$. Hence $\widehat T_-$ is injective; with (A2) and the bounded inverse theorem it is an isomorphism.
		
		(ii) $(SJ\widehat T_-q)_k=s_kj_kj_k^{-1}s_k\langle q,v_k\rangle=\langle q,v_k\rangle$. The map $SJ=U_Z^{-1}:H\to Z$ is an isomorphism, so $T^*=U_Z^{-1}\widehat T_-$ is one too.
		For $z\in c_{00}$, $\langle Tz,q\rangle=\sum_kz_k\langle v_k,q\rangle=\sum_kz_k\overline{\langle q,v_k\rangle}=\langle z,T^*q\rangle$. Both sides are continuous in $z\in Z$ (use $T:Z\to X\hookrightarrow H$ and $Z\hookrightarrow H$), so the identity extends to $Z$.
		
		(iii) $T^*=SJ\widehat T_-$ is the product of a Hilbert--Schmidt operator $SJ$ and a bounded operator, hence $T^*\in\cS_2(H)$. Its adjoint $(T^*)^*\in\cS_2$ satisfies $\langle(T^*)^*z,q\rangle=\langle z,T^*q\rangle=\langle Tz,q\rangle$ for all $q$, so $(T^*)^*=T$ on $Z$.
	\end{proof}
	
	\section{The Fredholm bridge: compactness plus completeness}\label{sec:fredholm}
	
	Hypotheses (A1) and (A2) look independent but are not. Let $N=\widehat T_+$ with $N_{nk}=\langle Ne_k,e_n\rangle=j_n^{-2}j_ks_k(v_k)_n$.
	
	\begin{lemma}[Duality identity]\label{lem:duality}
		Assume that $N=\widehat T_+$ is bounded and (A3). Then for $x\in X$,
		the identity
		\[
		N^*x=J^{2}\,\widehat T_-\,J^{-2}x
		\]
		holds coordinatewise. When (A2) is in force, the right-hand side is
		also the composition of bounded operators on $H$.
	\end{lemma}
	\begin{proof}
		For $k\ge1$, $(N^*x)_k=\langle N^*x,e_k\rangle=\langle x,Ne_k\rangle=\langle x,\eta_k\rangle=s_kj_k\langle x,J^{-2}v_k\rangle$ (the factors $s_k,j_k$ are real). Because $v_k\in X$ and $x\in X$, both $J^{-2}v_k$ and $J^{-2}x$ lie in $H$ and $\langle x,J^{-2}v_k\rangle=\sum_nx_n j_n^{-2}\overline{(v_k)_n}=\langle J^{-2}x,v_k\rangle$. Hence
		$(N^*x)_k=s_kj_k\langle J^{-2}x,v_k\rangle=j_k^2\bigl(j_k^{-1}s_k\langle J^{-2}x,v_k\rangle\bigr)=j_k^2(\widehat T_-J^{-2}x)_k$.
	\end{proof}
	
	So (A1) says that the matrix $N$ is an isomorphism of $H$, and by Lemma~\ref{lem:duality} (A2) says that $N$ is an isomorphism of the negative-order space with norm $\|J^2u\|$ (equivalently, that $N^*$ is an isomorphism of $X$). Under compactness both reduce to one uniqueness property.
	
		The weighted normalization reduces the problem to an identity-plus-compact
	operator. The remaining issue is injectivity. The following criterion
	shows how compactness, completeness of the columns, and the primal/dual
	identity fit together.

\begin{proposition}[Fredholm criterion]\label{prop:fredholm-criterion}
		Assume (A3) and
		\begin{itemize}[leftmargin=*]
			\item[\textup{(F$_+$)}] $\widehat T_{+,0}$ extends to a Fredholm operator
			$\widehat T_+$ on $H$ of index zero;
			\item[\textup{(F$_-$)}] $\widehat T_-$ maps $H$ into $H$ and is Fredholm
			of index zero;
			\item[\textup{(C)}] $\operatorname{span}\{v_k\}$ is dense in $H$.
		\end{itemize}
		Then (A1) and (A2) hold. Condition (C) may be replaced by \textup{(C$'$)}: if $z\in Z$ and $\sum_kz_kv_k=0$ then $z=0$.
	\end{proposition}
	\begin{proof}
		\emph{Step 1 (dual side).} By (F$_-$), $\widehat T_-$ is Fredholm of index $0$. If $\widehat T_-q=0$ then $\langle q,v_k\rangle=0$ for all $k$, so $q=0$ by (C). Injective of index $0$ means bijective: $\widehat T_-$ is an isomorphism, which gives (A2).
		
		\emph{Step 2 (primal side).} By (F$_+$), $N^*$ is Fredholm of index $0$. Let $x'\in X$. Put $w'=J^{-2}x'\in H$, $w=\widehat T_-^{-1}w'\in H$ and $x=J^2w\in X$. Lemma~\ref{lem:duality} gives
		$N^*x=J^2\widehat T_-J^{-2}J^2w=J^2\widehat T_-w=J^2w'=x'$.
		Hence $\Ran N^*\supset X$, which is dense in $H$. Since $N^*$ is Fredholm, its range is closed, so $N^*$ is onto; having index $0$, it is also injective. Thus $N^*$, and therefore $N=\widehat T_+$, is an isomorphism of $H$: this is (A1).
		
		\emph{Step 3 ((C$'$) instead of (C)).} By (F$_+$), $T:=U_X^{-1}\widehat T_+U_Z$ satisfies $Tz=\sum_kz_kv_k$ for $z\in Z$ (limit of $T P_Mz$). If $\widehat T_+x=0$ then $z=U_Z^{-1}x\in Z$ has $Tz=0$, so $z=0$ by (C$'$). Thus $\widehat T_+$ is injective; since it is Fredholm of index $0$, it is an isomorphism, which is (A1); as in the proof of Lemma~\ref{lem:adjoint}(i), $\operatorname{span}\{v_k\}$ is then dense, i.e.\ (C) holds, and Steps 1--2 apply.
	\end{proof}
	
	\begin{corollary}[Entrywise criterion]\label{cor:hs}
		If $\sum_{n,k}\bigl|j_n^{-2}j_ks_k(v_k)_n-\delta_{nk}\bigr|^2<\infty$ and $\sum_{n,k}\bigl|j_k^{-1}s_k(v_k)_n-\delta_{nk}\bigr|^2<\infty$, then \textup{(F$_\pm$)} hold with Hilbert--Schmidt remainders. If in addition \textup{(C)} or \textup{(C$'$)} holds, Propositions~\ref{prop:gramian-feedback} and \ref{prop:finite-limit} apply.
	\end{corollary}
	\begin{proof}
		The first sum is $\|N-I\|_{\cS_2}^2$ (matrix entries of the extension of $\widehat T_{+,0}$). The entries of $\widehat T_--I$ are $j_k^{-1}s_k\overline{(v_k)_n}-\delta_{kn}$, with the same moduli as in the second sum (since $\delta_{kn}$ is real). A matrix with square-summable entries defines a Hilbert--Schmidt operator on $H$.
	\end{proof}
	
	\begin{remark}
		Without compactness the two scale conditions cannot be merged: (A1) alone does not give $\Ran W=X$. With (F$_\pm$) they merge into the single uniqueness requirement (C). The Fredholm criterion is the infinite-dimensional counterpart of Proposition~\ref{prop:finite}(b): there invertibility of $V_M$ follows from "a polynomial of low degree with many zeros vanishes"; in the model of Section~\ref{sec:model}, (C) follows from "an entire function of order $\le\frac14$ that is small on the imaginary axis vanishes".
	\end{remark}
	
	
	\section{From finite Gramians to the infinite Fredholm map}\label{sec:limit}
	
	We define $C:=\ell\circ T^{-1}$ on $X$. By Lemma~\ref{lem:ell} and (A1),
	\begin{equation}\label{eq:Cbound}
	|Cy|=|\ell(T^{-1}y)|\le\|J\|_{\cS_2}\|T^{-1}y\|_Z\le\|J\|_{\cS_2}\|T^{-1}\|_{\mathcal L(X,Z)}\|y\|_X ,
	\end{equation}
	so $C\in X^*$. (Proposition~\ref{prop:gramian-feedback} will show that $C=\langle W^{-1}\cdot,g\rangle$ is the Gramian feedback.)

		The compactness and Fredholm arguments now provide a stable inverse for
	the normalized coordinate maps. We can therefore pass from the finite
	matrices to the infinite transformation and its feedback, in norms strong
	enough to control the closed-loop trajectories uniformly for all times.

\begin{proposition}[Finite-to-infinite convergence]\label{prop:finite-limit}
		Assume (A1)--(A3); for (b)--(d) assume also (F$_D$). Then:
		\begin{itemize}
			\item[a)] $\|P_MTP_M-T\|_{\cS_2}\to0$ and $\|W_M-W\|_{\cS_1}\to0$.
			\item[b)] $\widehat T_{+,M}=(I+P_M\cK_+P_M)D_0\to\widehat T_+$ in operator norm; there is $M_0$ such that for $M\ge M_0$ the operators $\widehat T_{+,M}$ and $V_M$ are invertible, $U_XV_MU_Z^{-1}=\widehat T_{+,M}|_{E_M}$, and $\widehat T_{+,M}^{-1}\to\widehat T_+^{-1}$ in operator norm.
			\item[c)] For $M\ge M_0$: $\|K_MP_M-C\|_{X^*}\to0$.
			\item[d)] For $y_0\in X$ let $y_M(t)=V_Me^{t\Gamma_M}V_M^{-1}P_My_0$ be the solution of the Galerkin closed loop $\dot y_M=(A_M+B_MK_M)y_M$, $y_M(0)=P_My_0$. Then
			$\sup_{t\ge0}\|y_M(t)-Te^{t\Gamma}T^{-1}y_0\|_X\to0$.
		\end{itemize}
	\end{proposition}
	
	\begin{proof}
		\emph{(a)} Since $T\in\cS_2(H)$ (Lemma~\ref{lem:adjoint}(iii)) and $P_M\to I$ strongly,
		$\|T(I-P_M)\|_{\cS_2}^2=\sum_{k>M}\|Te_k\|^2\to0$ and, applying this to $T^*\in\cS_2$, $\|(I-P_M)T\|_{\cS_2}=\|T^*(I-P_M)\|_{\cS_2}\to0$. From the identity
		$P_MTP_M-T=-P_MT(I-P_M)-(I-P_M)T$ we get $\|P_MTP_M-T\|_{\cS_2}\le\|T(I-P_M)\|_{\cS_2}+\|(I-P_M)T\|_{\cS_2}\to0$. With $V_M=P_MTP_M$ (as an operator on $H$),
		\[
		\|V_MV_M^*-TT^*\|_{\cS_1}\le\|(V_M-T)V_M^*\|_{\cS_1}+\|T(V_M-T)^*\|_{\cS_1}\le(\|V_M\|_{\cS_2}+\|T\|_{\cS_2})\|V_M-T\|_{\cS_2}\to0 .
		\]
		\emph{(b)} $\cK_+$ compact gives $\|(I-P_M)\cK_+\|\to0$ (uniform convergence on the compact set $\cK_+(\text{unit ball})$) and $\|\cK_+(I-P_M)\|=\|(I-P_M)\cK_+^*\|\to0$. Hence
		$P_M\cK_+P_M-\cK_+=-(I-P_M)\cK_+-P_M\cK_+(I-P_M)\to0$ in norm, i.e.\ $\widehat T_{+,M}\to\widehat T_+$ after multiplication by the fixed bounded operator $D_0$. Since $\widehat T_+$ is invertible (A1), $\widehat T_{+,M}$ is invertible for $M\ge M_0$ and $\widehat T_{+,M}^{-1}\to\widehat T_+^{-1}$ in norm (Neumann series: if $\delta_M:=\|\widehat T_{+,M}-\widehat T_+\|\,\|\widehat T_+^{-1}\|<1$, then $\widehat T_{+,M}^{-1}=\sum_{k\ge0}\bigl(\widehat T_+^{-1}(\widehat T_+-\widehat T_{+,M})\bigr)^k\widehat T_+^{-1}$ and $\|\widehat T_{+,M}^{-1}-\widehat T_+^{-1}\|\le\|\widehat T_+^{-1}\|\,\delta_M/(1-\delta_M)\to0$). By Lemma~\ref{lem:sections}, $U_XV_MU_Z^{-1}=\widehat T_{+,M}|_{E_M}$; as $\widehat T_{+,M}$ equals $D_0$ on $E_M^\perp$ and commutes with $P_M$, the block on $E_M$ is invertible, so $V_M$ is invertible and $V_M^{-1}=U_Z^{-1}\widehat T_{+,M}^{-1}U_X$ on $E_M$.
		
		\emph{(c)} Let $y\in X$, $q=U_Xy$, and $a_J=(s_kj_k)_k\in H$ (as $J\in\cS_2$). Then $z_M:=V_M^{-1}P_My=SJ\,\widehat T_{+,M}^{-1}P_Mq$ and
		\[
		K_MP_My=\bone_M^*z_M=\sum_ks_kj_k(\widehat T_{+,M}^{-1}P_Mq)_k=\langle\widehat T_{+,M}^{-1}P_Mq,a_J\rangle=\langle q,\widehat T_{+,M}^{-*}P_Ma_J\rangle,
		\]
		where we used that $\widehat T_{+,M}$ commutes with $P_M$. On the other hand $Cy=\ell(T^{-1}y)=\ell(SJ\widehat T_+^{-1}q)=\langle q,\widehat T_+^{-*}a_J\rangle$. Since $y\mapsto q$ is an isometry $X\to H$, the norm of the functional $K_MP_M-C$ on $X$ equals $\|\widehat T_{+,M}^{-*}P_Ma_J-\widehat T_+^{-*}a_J\|$, and
		\[
		\|\widehat T_{+,M}^{-*}P_Ma_J-\widehat T_+^{-*}a_J\|\le\|\widehat T_{+,M}^{-*}\|\,\|P_Ma_J-a_J\|+\|\widehat T_{+,M}^{-*}-\widehat T_+^{-*}\|\,\|a_J\|\longrightarrow0 .
		\]
		\emph{(d)} By Proposition~\ref{prop:finite}(c), $\dot y_M=V_M\Gamma_MV_M^{-1}y_M$, so $y_M(t)=V_Me^{t\Gamma_M}V_M^{-1}P_My_0$. With $q_0=U_Xy_0$ and because $\Gamma$ commutes with $U_Z$,
		$U_Xy_M(t)=\widehat T_{+,M}e^{t\Gamma}w_M$, $w_M=\widehat T_{+,M}^{-1}P_Mq_0\in E_M$, while $U_X(Te^{t\Gamma}T^{-1}y_0)=\widehat T_+e^{t\Gamma}w$, $w=\widehat T_+^{-1}q_0$. By (b),
		\[
		\|w_M-w\|\le
		\|\widehat T_{+,M}^{-1}-\widehat T_+^{-1}\|\,\|P_Mq_0\|
		+\|\widehat T_+^{-1}\|\,\|P_Mq_0-q_0\|\longrightarrow0.
		\]
		Also $\|e^{t\Gamma}\|_{\mathcal L(H)}\le e^{-\nu t}\le1$, and
		\[
		\|\widehat T_{+,M}e^{t\Gamma}w_M-\widehat T_+e^{t\Gamma}w\|\le\|\widehat T_{+,M}-\widehat T_+\|\,\|w_M\|+\|\widehat T_+\|\,\|w_M-w\|\to0
		\]
		uniformly in $t\ge0$.
	\end{proof}
	
	\begin{remark}[Reading of Proposition~\ref{prop:finite-limit}]
		The finite coordinate matrices $V_M$ of Proposition~\ref{prop:finite} are, after conjugation by the weights, the finite sections of $(I+\cK_+)D_0$; the finite pole-placement gains converge to the functional $C$ in the dual of the energy space; and the failure of the zero-extended raw inverses $V_M^{-1}P_M$ and $W_M^{-1}P_M$ to converge (Proposition~\ref{prop:noconv}) is not an obstruction because the \emph{normalized} inverses do converge. This is precisely the logical chain of Section~\ref{subsec:program}.
	\end{remark}
	
\begin{proposition}[The raw inverses cannot converge]\label{prop:noconv}
	Under (A1)--(A3), $W:=TT^*$ is compact, positive and injective on $H$,
	with $\Ran W=X$ and $W:H\to X$ an isomorphism; $W^{-1}$ is unbounded
	on $H$. Moreover, neither $V_M^{-1}P_M$ nor $W_M^{-1}P_M$ converges in
	operator norm on $H$, where each inverse is taken on $E_M$ and extended
	by zero on $E_M^\perp$.
\end{proposition}
\begin{proof}
	By Lemma~\ref{lem:adjoint}, $T^*:H\to Z$ and $T:Z\to X$ are
	isomorphisms, so $W=TT^*:H\to X$ is an isomorphism. Since
	$X\hookrightarrow H$ is compact, $W$ is compact as an operator on $H$.
	It is positive because $\langle Wq,q\rangle=\langle T^*q,T^*q\rangle$
	and injective. A bounded inverse of a compact injective operator on an
	infinite-dimensional space is impossible, so $W^{-1}$ is unbounded.

	For the finite matrices, regard $V_M$ as the finite-rank operator
	$P_MTP_M$ on $H$, and regard $W_M$ as its positive Gramian, extended by
	zero on $E_M^\perp$. By Proposition~\ref{prop:finite-limit}(a),
	$P_MTP_M\to T$ in norm and $W_M\to W$ in norm. Suppose first that
	$V_M^{-1}P_M\to R$ in operator norm. Since
	$(P_MTP_M)(V_M^{-1}P_M)=P_M$, it follows that
	$P_M\to TR$ in operator norm. The operator $TR$ is compact, being the
	product of the compact operator $T$ and a bounded operator. But
	$P_M\to I$ strongly, so the norm limit $TR$ must equal $I$, which is
	impossible on the infinite-dimensional space $H$.

	The same argument applies to the Gramian inverses. If
	$W_M^{-1}P_M\to Q$ in operator norm, then
	$W_M(W_M^{-1}P_M)=P_M$ implies $P_M\to WQ$ in norm. Since $W$ is
	compact, $WQ$ is compact, whereas the strong limit of $P_M$ is $I$.
	This is again impossible.
\end{proof}

	\section{The limiting Gramian feedback and exact similarity}\label{sec:infinite}
	
	\begin{lemma}[Rank-one perturbation]\label{lem:res}
		Assume (A1)--(A3) and let $C=\ell\circ T^{-1}\in X^*$. Let $A_{\rm cl}$ be the maximal-part realization on $X$ of $A_{-1}+BC$:
		$\Dom(A_{\rm cl})=\{y\in X:A_{-1}y+BCy\in X\}$, $A_{\rm cl}y=A_{-1}y+BCy$. For real $\lambda\in\rho(A)$ put $h(\lambda)=CR(\lambda,A_{-1})B$. Then
		\textup{(i)} if $h(\lambda)\ne1$, then $\lambda\in\rho(A_{\rm cl})$; \textup{(ii)} $h(\lambda)\to0$ as $\lambda\to+\infty$. In particular $\rho(A_{\rm cl})$ contains all large real $\lambda$.
	\end{lemma}
	\begin{proof}
		(i) Given $f\in X$, put $q=CR(\lambda,A)f/(1-h)$ and $y=R(\lambda,A)f+R(\lambda,A_{-1})Bq\in X$. Then $(\lambda-A_{-1})y=f+Bq$ and $Cy=CR(\lambda,A)f+hq=(1-h)q+hq=q$, so $A_{-1}y+BCy=\lambda y-f\in X$: thus $y\in\Dom(A_{\rm cl})$ and $(\lambda-A_{\rm cl})y=f$. If $y\in\Dom(A_{\rm cl})$ and $(\lambda-A_{\rm cl})y=0$, then $(\lambda-A_{-1})y=BCy$, so $y=R(\lambda,A_{-1})BCy$; applying $C$ gives $(1-h)Cy=0$, hence $Cy=0$ and $y=0$.
		
		(ii) Fix real $\lambda_0\in\rho(A)$ and $x_0:=R(\lambda_0,A_{-1})B\in X$ (since $R(\lambda_0,A_{-1})$ maps $X_{-1}$ onto $X$). Then $B=(\lambda_0-A_{-1})x_0$ and
		\[
		R(\lambda,A_{-1})B=R(\lambda,A_{-1})\bigl[(\lambda-A_{-1})+(\lambda_0-\lambda)\bigr]x_0=x_0+(\lambda_0-\lambda)R(\lambda,A)x_0 \longrightarrow x_0-x_0=0
		\]
		in $X$ as $\lambda\to+\infty$, because $\lambda R(\lambda,A)x_0\to x_0$ for $x_0\in X$ ($C_0$-semigroup) and $R(\lambda,A)x_0\to0$. Since $C$ is bounded on $X$, $h(\lambda)\to0$.
	\end{proof}
	
		We next identify the limiting feedback as a genuine Gramian formula and
	prove that the maximal-part realization of the boundary-controlled
	operator is exactly similar to the prescribed diagonal target.

\begin{proposition}[Gramian feedback and closed-loop similarity]\label{prop:gramian-feedback}
		Assume (A1)--(A3). Then:
		\begin{itemize}
		    
			\item[i)] $W=TT^*$ is positive, trace class, injective, and $W:H\to X$ is an isomorphism ($\|W^{-1}y\|\asymp\|y\|_X$).
			\item[ii)] $g:=\sum_kv_k$ converges in $H$, and $C=\langle W^{-1}\cdot,g\rangle$; thus $Cy=\sum_k(T^{-1}y)_k$ is the Gramian feedback, bounded on $X$.
			\item[iii)] $A_{\rm cl}=T\Gamma T^{-1}$ with $\Dom(A_{\rm cl})=T\Dom_Z(\Gamma)$, where $\Dom_Z(\Gamma)=\{z\in Z:\Gamma z\in Z\}$. In particular $A_{\rm cl}v_k=\gamma_kv_k$.
			\item[iv)] $e^{tA_{\rm cl}}=Te^{t\Gamma}T^{-1}$ is an analytic semigroup on $X$, with
			\[
			\|e^{tA_{\rm cl}}\|_{\mathcal L(X)}
			\le \|T\|_{\mathcal L(Z,X)}
			\|T^{-1}\|_{\mathcal L(X,Z)}e^{-\nu t},
			\qquad \sigma(A_{\rm cl})=\overline{\{\gamma_k\}}.
			\]
		\end{itemize}
	\end{proposition}
	
	\begin{proof}
		(i) $W$ is compact, positive, injective and an isomorphism onto $X$ by Proposition~\ref{prop:noconv}. $T\in\cS_2$ gives $W=TT^*\in\cS_1$.
		
		(ii) By Lemma~\ref{lem:adjoint}, $T^*:H\to Z$ is bounded, so $q\mapsto\ell(T^*q)$ is bounded on $H$ (Lemma~\ref{lem:ell}); let $g\in H$ be its Riesz representer: $\langle q,g\rangle=\ell(T^*q)$. With $g_M=\sum_{k\le M}v_k$ we have $\langle q,g_M\rangle=\ell_M(T^*q)$ because $(T^*q)_k=\langle q,v_k\rangle$. Hence
		$\|g-g_M\|=\sup_{\|q\|\le1}|(\ell-\ell_M)(T^*q)|\le\|\ell-\ell_M\|_{Z^*}\|T^*\|_{\mathcal L(H,Z)}\to0$.
		For $y=Tz$ with $z\in Z$: $W^{-1}y=(T^*)^{-1}T^{-1}Tz=(T^*)^{-1}z$, and $\langle W^{-1}y,g\rangle=\ell(T^*(T^*)^{-1}z)=\ell(z)=\ell(T^{-1}y)=Cy$.
		
		(iii) \emph{Inclusion $T\Gamma T^{-1}\subset A_{\rm cl}$.} Let $z\in\Dom_Z(\Gamma)$. Then $P_Mz\to z$ and $\Gamma P_Mz=P_M\Gamma z\to\Gamma z$ in $Z$. For the finite sum $z_{(M)}=P_Mz$, by \eqref{eq:resolvent-id},
		\[
		A_{-1}Tz_{(M)}+B\,\ell(z_{(M)})=\sum_{k\le M}z_k\bigl(A_{-1}v_k+B\bigr)=\sum_{k\le M}\gamma_kz_kv_k=T\Gamma z_{(M)} .
		\]
		As $M\to\infty$: $Tz_{(M)}\to Tz$ in $X$ so $A_{-1}Tz_{(M)}\to A_{-1}Tz$ in $X_{-1}$; $\ell(z_{(M)})\to\ell(z)=CTz$; and $T\Gamma z_{(M)}\to T\Gamma z$ in $X$. Hence $A_{-1}Tz+BCTz=T\Gamma z\in X$, i.e.\ $Tz\in\Dom(A_{\rm cl})$ and $A_{\rm cl}Tz=T\Gamma z$.
		
		\emph{Equality.} $\Gamma$ is diagonal on the Hilbert space $Z$ with $\gamma_k\le-\nu$, hence self-adjoint and negative, so for real $\lambda>-\nu$, $\lambda-\Gamma$ is bijective $\Dom_Z(\Gamma)\to Z$; conjugating by the isomorphism $T:Z\to X$, $\lambda-T\Gamma T^{-1}$ is bijective onto $X$. By Lemma~\ref{lem:res}, for large real $\lambda$ the operator $\lambda-A_{\rm cl}$ is injective. Let $y\in\Dom(A_{\rm cl})$ and choose $x\in\Dom(T\Gamma T^{-1})$ with $(\lambda-T\Gamma T^{-1})x=(\lambda-A_{\rm cl})y$. By the inclusion, $(\lambda-A_{\rm cl})x=(\lambda-A_{\rm cl})y$, so $x=y$. Thus $\Dom(A_{\rm cl})=\Dom(T\Gamma T^{-1})$ and the operators agree. Finally $A_{\rm cl}v_k=A_{\rm cl}Te_k=T\Gamma e_k=\gamma_kv_k$.
		
		(iv) $\Gamma$ generates a contraction-type analytic semigroup on $Z$ with $\|e^{t\Gamma}\|_{\mathcal L(Z)}\le e^{-\nu t}$; the similarity transports all of this to $X$.
	\end{proof}
	
	\begin{remark}[Two Gramians]\label{rem:twogramians}
		$W=TT^*$ uses the ambient $\ell^2$-adjoint. The adjoint of $T:Z\to X$ between the weighted Hilbert spaces is different, and the associated \emph{energy Gramian} $W_{\rm en}=TT^{*_{X,Z}}:X\to X$ satisfies $U_XW_{\rm en}U_X^{-1}=\widehat T_+\widehat T_+^*=(I+\cK_+)(I+\cK_+)^*$ (because $U_ZT^{*_{X,Z}}U_X^{-1}=(U_XTU_Z^{-1})^*$). This is bounded and boundedly invertible, whereas $W$ is compact with $\Ran W=X$. One must not write $W=(I+\cK_+)(I+\cK_+)^*$ on unweighted $\ell^2$.
	\end{remark}
	
	\section{Verification for the \texorpdfstring{KS}{KS} model and main result}
\label{sec:main-results}

Since $\pi^2k^2>a$ for $k>N_0$, the eigenvalue differences satisfy
	\begin{equation}\label{eq:gap}
	{\lambda_n-\lambda_k=\pi^2(n^2-k^2)\bigl(\pi^2(n^2+k^2)-a\bigr),\qquad
	|\lambda_n-\lambda_k|\ge c_0|n^4-k^4|,\qquad k>N_0,\quad n\ge1,}
	\end{equation}
	where $c_0:=\pi^2\bigl(\pi^2-a(N_0+1)^{-2}\bigr)>0$; the inequality holds because $n^2+k^2\ge(N_0+1)^2$. In particular, $\lambda_n-\lambda_k$ has the sign of $n-k$ for $k>N_0$.
	For the verification of the weighted Fredholm properties, define
	\[
	F_{nk}:=(-1)^n n(v_k)_n=\frac{c n^2}{\lambda_n+\gamma_k},
	\qquad \rho:=-\frac{d\pi^2}{c},
	\qquad D_\rho=\operatorname{diag}(\underbrace{1,\ldots,1}_{N_0},\rho,\rho,\ldots).
	\]
	Define the off-diagonal matrix $E$ by
	\[
	E_{nk}=\begin{cases}
	-\displaystyle\frac{d\pi^2n^2}{{\lambda_n-\lambda_k}-d\pi^2k^2},
	& k>N_0,\ n\ne k,\\[1ex]
	0,&\text{otherwise},
	\end{cases}
	\]
	and the finite-rank head correction $\Theta$ by
	$\Theta e_k=Fe_k-e_k$ for $k\le N_0$ and $\Theta e_k=0$ for
	$k>N_0$. Since $F_{kk}=-c/(d\pi^2)=\rho^{-1}$ for $k>N_0$,
	these definitions give the exact identity
	\begin{equation}\label{eq:FD-rho}
	FD_\rho=I+E+\Theta.
	\end{equation}
	
		We now verify the abstract Fredholm properties for the KS model.
	The leading diagonal part is normalized explicitly, and the off-diagonal
	remainder is shown to be Hilbert--Schmidt.

\begin{lemma}[Weighted Hilbert--Schmidt estimates]\label{lem:E}
		For every admissible $d>0$ there is $\delta_d>0$ such that
		\[
		|{\lambda_n-\lambda_k}-d\pi^2k^2|\ge\delta_d|n^4-k^4|,
		\qquad k>N_0,\quad n\ne k.
		\]
		Consequently the explicitly defined matrix $E$, together with $J^{-1}EJ$ and $J^{-1}E^*J$, belongs to $\mathcal S_2$.
	\end{lemma}
	\begin{proof}
		By \eqref{eq:gap}, for $n<k$ the denominator in absolute value is $\lambda_k-\lambda_n+d\pi^2k^2\ge c_0(k^4-n^4)$. For $n>k$ and $k\ge d\pi^2/(2c_0)$, the inequality $n^4-k^4\ge4k^3(n-k)\ge4k^3$ implies $d\pi^2k^2\le 2c_0k^3\le\frac12c_0(n^4-k^4)\le\frac12(\lambda_n-\lambda_k)$.
		For the finitely many smaller $k$, non-resonance gives a positive
		minimum of the ratio over $n>k$, since that ratio tends to $\pi^4$.
		This proves the lower bound. The entries of the three operators are
		bounded, respectively, by constants times
		\[
		\frac{n^2}{|n^4-k^4|},\qquad
		\frac{n^3}{k|n^4-k^4|},\qquad
		\frac{nk}{|n^4-k^4|}.
		\]
		Splitting the sum into $k<n/2$, $n/2\le k\le2n$ with $k\ne n$,
		and $k>2n$ shows that the squared entries in each row sum to
		$O(n^{-2})$. Summation over $n$ proves the three Hilbert--Schmidt
		claims. The finitely many head columns are finite-rank corrections.
	\end{proof}
	
		The preceding estimates give Fredholmness but not injectivity. To obtain
	an isomorphism, we prove that the resolvent columns are complete in the
	pivot space. The proof uses the fourth-order spectral growth through an
	entire-function argument.

\begin{lemma}[Completeness of the resolvent columns]\label{lem:complete}
		For every admissible $d>0$, the family $\{v_k:k\ge1\}$ is complete
		in $\ell^2$.
	\end{lemma}
	\begin{proof}
		Suppose $q\in\ell^2$ and $\langle q,v_k\rangle=0$ for all $k$.
		Put $\beta_n=b_nq_n$ and
		\[
		\Phi(z)=\sum_{n\ge1}\frac{\beta_n}{\lambda_n+z},\qquad
		P(z)=\prod_{n\ge1}(1+z/\lambda_n),\qquad
		\Pi(z)=\prod_{k\ge1}(1-z/\gamma_k).
		\]
		The series for $\Phi$ converges locally uniformly away from its poles,
		because $|\beta_n|\le Cn\|q\|$ and $\lambda_n\asymp n^4$.
		The function $h=P\Phi$ is entire and vanishes at every $\gamma_k$.
		To estimate its growth, take circles $|z|=\rho_m$ with
		$\rho_m=(\lambda_m+\lambda_{m+1})/2$ for large $m$. For the tail
		indices $n>N_0$, one has $\lambda_n>0$ and hence
		$|z+\lambda_n|\ge|\rho_m-\lambda_n|$. The finitely many head
		indices are handled separately: for all sufficiently large $m$,
		$|z+\lambda_n|\ge\rho_m-|\lambda_n|\ge\rho_m/2$ for $n\le N_0$.
		For the tail, splitting into $N_0<n<m/2$,
		$m/2\le n\le2m$, and $n>2m$ gives, by Cauchy--Schwarz,
		\[
		\sup_{|z|=\rho_m}|\Phi(z)|
		\le C\|q\|_{\ell^2}
		\left(\sum_{n>N_0}\frac{n^2}{|\rho_m-\lambda_n|^2}\right)^{1/2}
		+O(\rho_m^{-1})\|q\|_{\ell^2}
		\le C\|q\|_{\ell^2}.
		\]
		Here $|\rho_m-\lambda_n|\gtrsim m^4$ in the first region,
		$\gtrsim m^3$ in the middle region, and $\gtrsim n^4$ in the last
		region. Since $P$ has order $1/4$ and
		$\rho_{m+1}/\rho_m\to1$, the maximum-modulus principle gives
		order at most $1/4$ for $h$. The canonical product $\Pi$ has simple
		zeros precisely at the $\gamma_k$ and order $1/4$. If $h$ is not
		identically zero, its genus-zero Hadamard factorization contains
		$\Pi$ as a subproduct; removing these zeros shows that
		$g=h/\Pi$ is entire of order at most $1/4$. If $h\equiv0$, the
		conclusion of the lemma follows immediately.
		On the imaginary axis, dominated convergence gives $\Phi(iy)\to0$.
		For the tail poles,
		\[
		\frac{1-iy/\gamma_k}{1+iy/\lambda_k}
		=\left(1+\frac{d\pi^2k^2}{\lambda_k+iy}\right)
		\frac{\lambda_k}{\lambda_k+d\pi^2k^2}.
		\]
		The product of the second factors converges to a nonzero limit because
		$\sum k^2/\lambda_k<\infty$, and the product of the first factors tends
		to $1$ by dominated convergence. The finitely many head factors have
		nonzero limits. Hence $\Pi(iy)/P(iy)$ tends to a nonzero constant and
		$g(iy)\to0$. Phragm\'en--Lindel\"of in the right and left half-planes and Liouville's
		theorem imply $g\equiv0$. Thus $\Phi\equiv0$, all its residues
		$\beta_n$ vanish, and $q=0$ since $b_n\ne0$.
	\end{proof}
	
		With compactness and completeness established, the abstract criterion
	can now be applied. This proposition verifies the hypotheses from the
	model parameters; they are not additional assumptions in the main result.

\begin{proposition}[Verification of the weighted Fredholm properties]
		\label{prop:verify}
		For every admissible $d>0$, the KS plant satisfies the model-specific
		versions of (A1)--(A3) and (F$_D$) defined in Section~\ref{sec:weights}.
		More precisely, the normalized primal and dual column maps are Fredholm
		of index zero, the columns are complete in $\ell^2$, and $v_k\in X$
		for every $k$. Consequently both weighted synthesis/analysis maps are
		isomorphisms. Thus (A1)--(A3) are verified properties of this plant, not
		additional assumptions on the main result.
	\end{proposition}
	\begin{proof}
		Here $J=\operatorname{diag}(1/n)$ and $S=\operatorname{diag}((-1)^n)$.
		In the notation of Section~\ref{sec:weights}, the normalized maps have
		matrix representations
		\[
		\widehat T_{+,0}=SJ^{-1}FJS,\qquad
		\widehat T_-=SJ^{-1}F^*JS.
		\]
		Using \eqref{eq:FD-rho} and the commutation of $D_\rho$ with $J,S$ gives
		\[
		\widehat T_+=(I+K_+)D_\rho^{-1},\qquad
		\widehat T_-=D_\rho^{-1}(I+K_-),
		\]
		where
		\[
		K_+=SJ^{-1}(E+\Theta)JS,\qquad
		K_-=SJ^{-1}(E+\Theta)^*JS.
		\]
		Lemma~\ref{lem:E} gives the Hilbert--Schmidt property for the parts
		containing $E$. For each fixed head column $k\le N_0$,
		$\Theta_{nk}=O(n^{-2})$ as $n\to\infty$; there are only finitely many
		such columns, and the corresponding weighted columns and rows are in
		$\ell^2$. Hence the two weighted transforms of $\Theta$ are also
		Hilbert--Schmidt. Thus $K_+,K_-\in\mathcal S_2$, so both normalized
		maps are Fredholm of index zero. Since $D_\rho$ is boundedly invertible,
		this also proves (F$_D$).
		
		Before applying the Fredholm criterion, we verify the column regularity
		condition (A3). For each fixed $k$,
		\[
		\sum_{n\ge1}n^4|(v_k)_n|^2
		=\sum_{n\ge1}\frac{n^4|b_n|^2}{|\lambda_n+\gamma_k|^2}<\infty,
		\]
		since the summand is $O(n^{-2})$ as $n\to\infty$. Thus $v_k\in X$.
		
		Lemma~\ref{lem:complete} says that $\{v_k\}$ is complete in $\ell^2$.
		If $\widehat T_-q=0$, then $\langle q,v_k\rangle=0$ for all $k$,
		so completeness gives $q=0$. The dual Fredholm map, having index zero,
		is therefore onto and boundedly invertible. The duality identity and
		Fredholm criterion of Proposition~\ref{prop:fredholm-criterion} then
		show that the primal map is also a bounded isomorphism. This proves
		(A1) and (A2); importantly, completeness gives injectivity on the dual
		side, while the Fredholm index and duality argument are what give the
		primal isomorphism.
	\end{proof}
	
		All ingredients of the concrete stabilization theorem are now available.
	We first define the generalized Gramian and the boundary observation
	functional that enter its formula. Put
\[
D_b=\operatorname{diag}(b_n):X\to Z,\qquad
B^*y:=\sum_{n\ge1}b_ny_n\quad(y\in X).
\]
Since $b_n=c n(-1)^n$ and the norms of $X$ and $Z$ are weighted by
$n^2$ and $n$, respectively,
\[
\|D_by\|_Z^2=c^2\sum_{n\ge1}n^4|y_n|^2
=c^2\|y\|_X^2;
\]
thus $D_b:X\to Z$ is an isomorphism. Also $B^*\in X^*$, by
Cauchy--Schwarz. With the synthesis isomorphism $T:Z\to X$ from the
preceding sections, define
\[
\Gamma_\infty:=-TD_b\in\mathcal L(X),\qquad
\widetilde A:=\operatorname{diag}(\gamma_n)\text{ on }c_{00}.
\]
In particular, $\Gamma_\infty$ is an isomorphism of $X$. It is the
nonsymmetric generalized Gramian; it is distinct from the positive
column Gramian $W=TT^*$.

\begin{theorem}[Boundary-diffusion spectral assignment]\label{thm:main}
		Let $a\ge0$, $\mu\ge0$, $a\ne\pi^2(n^2+m^2)$ for all $n\ne m$, $\mu\ne\pi^4n^4-a\pi^2n^2$ for all $n$, and choose pairwise distinct head poles
		$\gamma_1,\ldots,\gamma_{N_0}<0$ with $\gamma_j\ne-\lambda_n$ for all
		$n$. For every $d\in(0,\infty)\setminus\Sigma_+$ and every actuator
		gain $\kappa>0$, set $\gamma_k=-\lambda_k-d\pi^2k^2$ for $k>N_0$.
		Then:
		\begin{itemize}
			\item[i)] The resolvent columns $(v_k)_n=b_n/(\lambda_n+\gamma_k)$ are well-defined
			and complete. The synthesis map $T_0z=\sum_k z_kv_k$, initially defined
			for finitely supported $z$, extends uniquely to an isomorphism
			$T:Z=H_0^1(0,1)\to X=H^2(0,1)\cap H_0^1(0,1)$ and to a
			Hilbert--Schmidt operator on $L^2(0,1)$. The positive column Gramian
			$W=TT^*$ (using this $L^2$ extension) is trace class, injective on
			$L^2(0,1)$, and $\operatorname{Ran}W=X$.
			\item[ii)] The feedback
			\[
			Cy=\ell(T^{-1}y)=\langle W^{-1}y,g\rangle
			=-B^*\Gamma_\infty^{-1}y,
			\qquad g=\sum_{k\ge1}v_k\quad\text{(convergence in }L^2(0,1)\text{)},
			\]
			is bounded on $X$. 
			\item[iii)] The closed-loop generator on $X$ is similar to the diagonal target
			generator $\Gamma=\operatorname{diag}(\gamma_k)$ on $Z$: 
			$A_{\rm cl}=T\Gamma T^{-1}$.
			It generates an analytic exponentially stable semigroup on $X$, with
			\[
			\|e^{tA_{\rm cl}}\|_{\mathcal L(X)}
			\le \|T\|_{\mathcal L(Z,X)}
			\|T^{-1}\|_{\mathcal L(X,Z)}e^{-\nu t},
			\quad
			\nu=\min\left\{
			\begin{aligned}
			&\lambda_{N_0+1}+d\pi^2(N_0+1)^2,\\
			&\min_{1\le j\le N_0}(-\gamma_j)
			\end{aligned}
			\right\},
			\]
			where the second term is $+\infty$ if $N_0=0$.
			\item[iv)] The generalized Gramian $\Gamma_\infty$ is an isomorphism of $X$
			and satisfies, on finite sine sums,
			\[
			A_{-1}\Gamma_\infty-\Gamma_\infty\widetilde A=BB^*.
			\]
			This is an algebraic Sylvester characterization and requires no backward
			semigroup.
			\item[v)] The finite-dimensional gains $K_M=\mathbf1_M^*V_M^{-1}$ are defined
			for every $M$, assign the first $M$ poles exactly, and converge in $X^*$
			to $C$ as in Proposition~\ref{prop:finite-limit}.
		\end{itemize}
		All the weighted Fredholm properties used here are verified for this
		KS plant in Proposition~\ref{prop:verify}; they are not assumptions
		added to the theorem.
	\end{theorem}
	
	\begin{proof}
		For $k>N_0$,
		\[
		\lambda_n+\gamma_k={\lambda_n-\lambda_k}-d\pi^2k^2.
		\]
		For $n=k$ this is $-d\pi^2k^2\ne0$, and for $n<k$ it is strictly
		negative by \eqref{eq:gap}. For $n>k$ it can vanish only when $d=(\lambda_n-\lambda_k)/(\pi^2k^2)$, which is excluded by the first family in
		$\Sigma_+$. A collision between a tail pole and a head pole is excluded
		by the second family in $\Sigma_+$. By \eqref{eq:gap}, $\lambda_k>0$ is increasing in $k>N_0$, so the tail poles are strictly decreasing and negative, and $\lambda_k+d\pi^2k^2$ is increasing in $k>N_0$. Hence the
		least stable tail decay rate is
		$\lambda_{N_0+1}+d\pi^2(N_0+1)^2$.
		
		The exceptional set is locally finite. Indeed, by \eqref{eq:gap}, for $n>k>N_0$,
		\[
		\frac{\lambda_n-\lambda_k}{\pi^2k^2}
		{{}\ge\frac{c_0}{\pi^2}\,\frac{n^4-k^4}{k^2}\ge\frac{4c_0}{\pi^2}\,k},
		\]
		and for fixed $k$ this quantity tends to infinity with $n$. The second
		family has positive elements only when $\lambda_k<-\gamma_j$, which
		holds for only finitely many $k$ for each of the finitely many head poles.
		Thus $\Sigma_+\cap(0,R]$ is finite for every $R>0$.
		
		Proposition~\ref{prop:verify} proves the weighted Fredholm properties
		(A1)--(A3) and (F$_D$) for every admissible $d$; in particular, none of
		these properties is being assumed. We may therefore apply the two
		supporting propositions established above: the Gramian-feedback
		proposition gives (i)--(iii), while the finite-section convergence
		proposition gives (v). Together, they also yield the stated decay
		estimate.
		
		For the generalized Gramian, $D_b:X\to Z$ is an isomorphism because
		\[
		\|D_bx\|_Z^2=\sum_n n^2|b_nx_n|^2
		=c^2\sum_n n^4|x_n|^2=c^2\|x\|_X^2.
		\]
		Hence $\Gamma_\infty=-TD_b$ is an isomorphism of $X$. The boundary functional
		$B^*:X\to\mathbb C$ is bounded, since
		\[
		|B^*y|=\left|c\sum_n n(-1)^ny_n\right|
		\le c\left(\sum_n n^{-2}\right)^{1/2}
		\left(\sum_n n^4|y_n|^2\right)^{1/2}.
		\]
		From $A_{-1}v_n+B=\gamma_nv_n$ we obtain
		$(A_{-1}-\gamma_n)(-v_n)=B$; since
		$\Gamma_\infty e_n=-b_nv_n$, it follows that
		\[
		(A_{-1}\Gamma_\infty-\Gamma_\infty\widetilde A)e_n
		=b_nB=BB^*e_n.
		\]
		Thus the Sylvester identity holds on finite sine sums. Also, for $y=Tz$,
		$\Gamma_\infty^{-1}y=-D_b^{-1}z$, and consequently
		$-B^*\Gamma_\infty^{-1}y=\sum_nz_n=Cy$. This proves (iv).
	\end{proof}

	\begin{remark}[The gain $\kappa$ is a normalization]\label{rem:kappa}
		The target poles $\gamma_k$ do not depend on $\kappa$, while $b_n=cn(-1)^n$ with $c=\kappa\sqrt2\pi$. Hence the columns are $v_k=c\,v_k^{(1)}$,
		where $v_k^{(1)}$ corresponds to $c=1$, so $T=cT_1$ and $C=\ell\circ T^{-1}=c^{-1}C_1$. Consequently the physical feedback $y_{xx}(1)=\kappa Cy=C_1y/(\sqrt2\pi)$,
		the closed-loop generator $A_{\rm cl}=T\Gamma T^{-1}$, the semigroup, the rate $\nu$, the constant $\|T\|\|T^{-1}\|$ and the numbers $r_n$ below
		are all independent of $\kappa$; only $u=Cy$ scales like $1/\kappa$. In particular no smallness (or largeness) condition on $\kappa$ can occur, and
		$\kappa$ plays no role in the constants.
	\end{remark}

	\subsection{The feedback in closed form: \texorpdfstring{spring}{spring} plus correction}
	
	For $n\ge1$ define
	\begin{equation}\label{eq:q-kappa}
	q_n=\prod_{\substack{m\ge1\\m\ne n}}
	\frac{\lambda_n+\gamma_m}{\lambda_n-\lambda_m},
	\qquad
	\kappa_n=\frac{\gamma_n+\lambda_n}{b_n}\,q_n.
	\end{equation}
	All products are understood in their convergent canonical order.
	
	\begin{lemma}[A lattice sum]\label{lem:sum}
		For every $n\ge1$,
		\[
		\sum_{\substack{m\ge1\\m\ne n}}\frac{m^2}{n^4-m^4}
		=-\frac{\pi\coth(\pi n)}{4n}+\frac1{8n^2}.
		\]
		Moreover $\sum_{m\ne n}\dfrac{m^2}{|n^4-m^4|}\le C\dfrac{\log(n+1)}{n}$ and
		$\sum_{m\ne n}\Bigl(\dfrac{m^2}{n^4-m^4}\Bigr)^2\le\dfrac C{n^2}$.
	\end{lemma}
	\begin{proof}
		By partial fractions, $\dfrac{m^2}{n^4-m^4}=\dfrac12\Bigl[\dfrac1{n^2-m^2}-\dfrac1{n^2+m^2}\Bigr]$.
		Since $\dfrac1{m^2-n^2}=\dfrac1{2n}\Bigl(\dfrac1{m-n}-\dfrac1{m+n}\Bigr)$, telescoping gives
		$\sum_{m\ne n}\dfrac1{m^2-n^2}=\dfrac1{2n}\Bigl(H_n-H_{n-1}+\dfrac1{2n}\Bigr)=\dfrac3{4n^2}$,
		where $H_k$ are the harmonic numbers. From the expansion
		$\pi\coth(\pi n)=\dfrac1n+2n\sum_{m\ge1}\dfrac1{n^2+m^2}$ we get
		$\sum_{m\ne n}\dfrac1{n^2+m^2}=\dfrac{\pi\coth(\pi n)}{2n}-\dfrac1{n^2}$. Hence the sum equals
		$\dfrac12\Bigl[-\dfrac3{4n^2}-\dfrac{\pi\coth(\pi n)}{2n}+\dfrac1{n^2}\Bigr]$, which is the stated value.
		For the two estimates split the sum into $m<n/2$, $n/2\le m\le2n$ ($m\ne n$) and $m>2n$.
		In the middle range, factorization gives
		$|n^4-m^4|=|n-m|(n+m)(n^2+m^2)\ge\frac{15}{8}n^3|n-m|$.
		Since $m^2\le4n^2$ there, the first-moment contribution is at most
		$C\sum_{1\le j\le n}(nj)^{-1}\le C\log(n+1)/n$, and the squared contribution is at most
		$C n^{-2}\sum_{j\ge1}j^{-2}\le Cn^{-2}$.
		On the outer ranges, $|n^4-m^4|\ge c n^4$ for $m<n/2$ and
		$|n^4-m^4|\ge c m^4$ for $m>2n$; summing gives $O(n^{-1})$ for the first moment and $O(n^{-3})$ for the squared sum. The same splitting also yields
		$\sup_{m\ne n}m^2/|n^4-m^4|\le C/n$.
	\end{proof}
	
		The theorem above establishes the feedback as an element of the dual of
	the energy space. We now compute its modal coefficients, which separates
	the leading spring term from the lower-order spectral correction.

\begin{theorem}[Explicit feedback coefficients]\label{thm:feedback}
		For every admissible $d>0$, the Gramian feedback of Theorem~\ref{thm:main} is
		\[
		Cy=\sum_{n\ge1}\kappa_n y_n,\qquad
		\kappa_n=\frac{\gamma_n+\lambda_n}{b_n}
		\prod_{m\ne n}\frac{\lambda_n+\gamma_m}{\lambda_n-\lambda_m}.
		\]
		Moreover,
		\[
		q_n=1+\frac{d}{4\pi n}+O\!\left(\frac1{n^2}\right),\qquad
		\kappa_n=-\frac{d\pi^2}{c}(-1)^n\Bigl(n+\frac d{4\pi}\Bigr)+O\!\left(\frac1n\right)\quad(n\to\infty),
		\qquad\frac{|\kappa_n|}{n}\longrightarrow\frac{d\pi^2}{c}.
		\]
	\end{theorem}
	
	\begin{proof}
		For $m>N_0$, $m\ne n$, the factor in $q_n$ is
		$1-\frac d{\pi^2}\tilde a_{nm}$ with
		\[
		{\tilde a_{nm}=\frac{\pi^4m^2}{\lambda_n-\lambda_m}
		=a_{nm}\Bigl(1+\frac{a}{\pi^2(n^2+m^2)-a}\Bigr),\qquad} a_{nm}=\frac{m^2}{n^4-m^4},
		\]
		by the identity in \eqref{eq:gap}, while the finitely many head factors are $1+O(n^{-4})$ as $n\to\infty$.
		For each fixed $n$, $\tilde a_{nm}=O(m^{-2})$ as $m\to\infty$, so the product converges, and it is nonzero by non-resonance.
		For $\pi^2n^2\ge2a$, $|\tilde a_{nm}-a_{nm}|\le\frac{2a}{\pi^2n^2}|a_{nm}|$. Hence, by Lemma~\ref{lem:sum}, $\sum_{m\ne n}|\tilde a_{nm}|\le C\log(n+1)/n$, $\sup_{m\ne n}|\tilde a_{nm}|\le C/n$, $\sum_{m\ne n}\tilde a_{nm}^2\le Cn^{-2}$, and $\sum_{m\ne n}\tilde a_{nm}=\sum_{m\ne n}a_{nm}+O(n^{-2})$. Using $|\log(1-x)+x|\le x^2$ for $|x|\le\frac12$
		(valid for all factors once $n$ is large) and the exact value of $\sum_{m\ne n}a_{nm}$ from Lemma~\ref{lem:sum}
		(the finitely many omitted head indices change it by $O(n^{-4})$), we obtain
		\[
		\log q_n=-\frac d{\pi^2}\Bigl(-\frac{\pi\coth(\pi n)}{4n}+\frac1{8n^2}\Bigr)+O(n^{-2})=\frac d{4\pi n}+O(n^{-2}),
		\]
		since $\coth(\pi n)=1+O(e^{-2\pi n})$. Hence $q_n=1+\frac d{4\pi n}+O(n^{-2})$.
		Since $\gamma_n+\lambda_n=-d\pi^2n^2$ on the tail and $b_n=cn(-1)^n$, we get $\kappa_n=-\frac{d\pi^2}{c}(-1)^nnq_n$, which gives the stated expansion and $|\kappa_n|=O(n)$.
		
		It remains to identify the coefficients with $C=\ell\circ T^{-1}$. Define
		\[
		P(z)=\prod_{m\ge1}\left(1+\frac z{\lambda_m}\right),\qquad
		\Pi(z)=\prod_{m\ge1}\left(1-\frac z{\gamma_m}\right),\qquad
		L=\prod_{m\ge1}\left(-\frac{\lambda_m}{\gamma_m}\right).
		\]
		The product defining $L$ converges to a nonzero number: on the tail,
		$-\lambda_m/\gamma_m=\lambda_m/(\lambda_m+d\pi^2m^2)=1+O(m^{-2})$,
		and there are only finitely many head factors. Put
		$\theta(z)=\Pi(z)/(L P(z))$. It has simple poles at $-\lambda_n$
		and zeros at $\gamma_k$. Writing $P(z)=(1+z/\lambda_n)P_n(z)$,
		a direct residue calculation gives
		\[
		\mathop{\rm Res}_{z=-\lambda_n}\theta(z)
		=\frac{\lambda_n\Pi(-\lambda_n)}{L P_n(-\lambda_n)}
		=\frac{\lambda_n}{L}\frac{\gamma_n+\lambda_n}{\gamma_n}
		\prod_{m\ne n}\frac{\lambda_n+\gamma_m}{\lambda_n-\lambda_m}
		\left(-\frac{\lambda_m}{\gamma_m}\right)
		=-(\gamma_n+\lambda_n)q_n.
		\]
		Set $x_n=(\gamma_n+\lambda_n)q_n$ and
		\[
		\Omega(z)=\theta(z)-1+\sum_{n\ge1}\frac{x_n}{z+\lambda_n}.
		\]
		The residues cancel, so $\Omega$ is entire. Since $|x_n|\le Cn^2$,
		the sum is uniformly bounded on the standard circles
		$|z|=\rho_m$ midway between consecutive $\lambda_m$'s:
		\[
		\sum_{n<2m}\frac{Cn^2}{m^3}
		+\sum_{n\ge2m}\frac{Cn^2}{\lambda_n}\le C.
		\]
		Thus, on these circles, $|\Omega(z)P(z)|\le C(|\Pi(z)|+|P(z)|)$; since
		$P$ and $\Pi$ have order $1/4$ and $\rho_{m+1}/\rho_m\to1$, the
		entire function $F:=\Omega P$ has order at most $1/4$. Its zeros
		contain all the simple zeros $-\lambda_n$ of the genus-zero canonical
		product $P$. Hadamard factorization for order below one has no
		nonconstant exponential factor; removing the subproduct $P$ from the
		canonical product for $F$ shows that $\Omega=F/P$ is entire of order
		at most $1/4$. On the imaginary axis
		$\theta(iy)\to1$ by the definition of $L$, while the series tends to
		zero by dominated convergence using $\sum_n n^2/|\lambda_n|<\infty$.
		Thus $\Omega(iy)\to0$. Phragm\'en--Lindel\"of and Liouville give
		$\Omega\equiv0$. At $z=\gamma_k$, where $\theta$ vanishes, we obtain
		\[
		\sum_{n\ge1}\frac{x_n}{\lambda_n+\gamma_k}=1.
		\]
		Now $C'y=\sum_n\kappa_ny_n$ is bounded on $X$, because
		$|\kappa_n|=O(n)$ and $X$ has norm equivalent to
		$(\sum n^4|y_n|^2)^{1/2}$. The last identity says $C'v_k=1=Cv_k$
		for every $k$. Since the span of the columns is dense in $X$ and
		both functionals are continuous, $C'=C$.
	\end{proof}
	
	\begin{corollary}[Spring plus a lower-order correction]\label{cor:spring}
		For sufficiently regular states, the feedback boundary condition
		$y_{xx}(t,1)=\kappa Cy(t)$ can be written
		\begin{equation}\label{eq:spring}
		y_{xx}(t,1)=-\frac d2\,y_x(t,1)+\sum_{n\ge1}r_ny_n(t),
		\qquad r_n:=\kappa\kappa_n+\frac{d\pi}{\sqrt2}(-1)^n n=-\frac{d^2}{4\sqrt2}(-1)^n+O\!\left(\frac1n\right).
		\end{equation}
		The correction functional is bounded on the corresponding Sobolev scale
		$\{y:\sum_n n^{2s}|y_n|^2<\infty\}$ for every $s>1/2$.
	\end{corollary}
	
	\begin{proof}
		For $n>N_0$, substitute $\gamma_n+\lambda_n=-d\pi^2n^2$ and
		$b_n=cn(-1)^n$ into \eqref{eq:q-kappa}. The part obtained by replacing $q_n$ with $1$ is exactly
		$-\frac d2y_x(1)$, using the sine expansion of the boundary slope and
		$c=\kappa\sqrt2\pi$. The remainder has coefficients
		$r_n=\kappa\kappa_n+\frac{d\pi}{\sqrt2}(-1)^nn=-\frac{d\pi}{\sqrt2}(-1)^nn(q_n-1)$ (using $\kappa\pi^2/c=\pi/\sqrt2$), and
		Theorem~\ref{thm:feedback} gives $n(q_n-1)=\frac d{4\pi}+O(1/n)$, so
		$r_n=-\frac{d^2}{4\sqrt2}(-1)^n+O(1/n)$; this proves \eqref{eq:spring}. The finitely many head modes only change finitely many coefficients. Finally,
		$\sum_n n^{-2s}|r_n|^2<\infty$ for every $s>1/2$, since $(r_n)$ is bounded.
	\end{proof}
	
	The leading term in \eqref{eq:spring} is a spring of stiffness $d/2$ at the hinged end $x=1$, and its contribution to the $L^2$ balance is nonpositive. For the spring alone, the formal energy identity is
	\[
	\frac12\frac{d}{dt}\|y\|_{L^2}^2
	=-\frac d2|y_x(1)|^2-\|y_{xx}\|_{L^2}^2{{}+a\|y_x\|_{L^2}^2}+\mu\|y\|_{L^2}^2.
	\]
	The spring alone does not assign the unstable poles and does not produce the exact target spectrum. The lower-order correction in \eqref{eq:spring} supplies the exact modal shifts, places the finitely many unstable head poles, and makes the closed loop similar to \eqref{eq:target-pde}. Thus, for this plant, the Fredholm spectral transformation is realized physically as a spring completed by a lower-order correction.
	
	\subsection{The physical Fredholm kernel}
	
		The same synthesis map also has a concrete physical-space realization.
	The following result identifies its integral kernel by a fourth-order
	boundary-value problem, and distinguishes it from the kernel of the
	normalized second-kind Fredholm operator.

\begin{theorem}[Physical kernel of the spectral transformation]\label{thm:physical}
		For each $k\ge1$, let $g_k$ solve
		\[
		g_k''''{{}+a\,g_k''}-\mu g_k+\gamma_kg_k=0,\quad
		g_k(0)=g_k(1)=0,\quad g_k''(0)=0,\quad g_k''(1)=\kappa.
		\]
		Then this boundary-value problem has a unique solution,
		$\langle g_k,\phi_n\rangle=b_n/(\lambda_n+\gamma_k)=(v_k)_n$, and
		\[
		G(x,\xi)=\sum_{k\ge1}g_k(x)\phi_k(\xi)
		\]
		converges in $L^2((0,1)^2)$ and is the kernel of $T$.
	\end{theorem}
	\begin{proof}
		Pair the differential equation with $\phi_n$ and integrate by parts four
		times in the fourth-order term and twice in the second-order term. The boundary conditions leave only
		$-\kappa\phi_n'(1)$, giving
		$(\lambda_n+\gamma_k)\langle g_k,\phi_n\rangle=b_n$.
		Non-resonance gives uniqueness and the Fredholm alternative gives
		existence. Since $T$ is Hilbert--Schmidt on $L^2$,
		$\sum_k\|g_k\|_{L^2}^2=\sum_k\|v_k\|_{\ell^2}^2<\infty$;
		the displayed kernel therefore converges in $L^2$ and represents $T$.
	\end{proof}
	
	\begin{corollary}[Second-kind Fredholm kernel]\label{cor:fredholm}
		For $D_\rho=\operatorname{diag}(1,\ldots,1,\rho,\rho,\ldots)$ from
		Theorem~\ref{thm:main}, the diagonally renormalized map
		$\widehat T_+D_\rho=U_XTU_Z^{-1}D_\rho=I+\mathcal K_+$
		is boundedly invertible on $\ell^2$, with $\mathcal K_+\in\mathcal S_2$.
		Under the sine-basis identification of $\ell^2$ with $L^2(0,1)$,
		$\mathcal K_+$ has an $L^2((0,1)^2)$ kernel
		\[
		\mathscr K(x,\xi)=\sum_{n,k\ge1}(\mathcal K_+)_{nk}
		\phi_n(x)\phi_k(\xi).
		\]
		Thus the normalized Fredholm equation $q=w+\int_0^1\mathscr K(\cdot,\xi)
		w(\xi)\,d\xi$ is uniquely solvable in $L^2(0,1)$.
	\end{corollary}
	
	\begin{remark}[Two different kernels]\label{rem:kernels}
		$G$ is the kernel of $T$ itself, a compact operator on unweighted
		$L^2$ which is an isomorphism only between $H_0^1$ and
		$H^2\cap H_0^1$. By contrast, $\mathscr K$ is the kernel of the
		diagonally renormalized second-kind Fredholm map $I+\mathcal K_+$ on $L^2$.
		There is no contradiction between compactness of $T$ on pivot $L^2$
		and invertibility of $I+\mathcal K_+$: they act between different
		norm pairs. Neither transformation is asserted to be of Volterra type.
	\end{remark}
	
	\subsection{Proof of Theorem~\ref{thm:assembled}}\label{subsec:proof-main}

	\begin{proof}[Proof of Theorem~\ref{thm:assembled}]
		Let $C=\ell\circ T^{-1}$ be the functional of Theorem~\ref{thm:main}(ii). By Theorem~\ref{thm:feedback}, $Cy=\sum_n\kappa_ny_n$ with $\kappa_n$ given by \eqref{eq:q-kappa}. Since $b_n=\kappa\sqrt2\,\pi\,n(-1)^n$, one has $\kappa\kappa_n=k_n$, so \eqref{eq:law} is the law $y_{xx}(t,1)=\kappa\,Cy(t)$, and the operator \eqref{eq:Acl-def} is the operator $A_{\rm cl}$ of Lemma~\ref{lem:res}.

		\emph{(i) and (ii).} Theorem~\ref{thm:main}(iii) gives $A_{\rm cl}=T\Gamma T^{-1}$, the analytic semigroup $e^{tA_{\rm cl}}=Te^{t\Gamma}T^{-1}$, and the decay estimate in the norm of $X$ with the constants $K$ and $\nu$ of \eqref{eq:nu-main}. Since $\|y\|_X=\pi^{-2}\|y_{xx}\|_{L^2}$, this is \eqref{eq:decay-main}. Put $z(t)=e^{t\Gamma}T^{-1}y_0$. The operator $\Gamma=\operatorname{diag}(\gamma_k)$ on $Z=H_0^1(0,1)$ is the realization of \eqref{eq:target-main} in the sine basis, because the eigenvalue of the right side of \eqref{eq:target-main-a} on $\phi_k$ is $-\lambda_k-d\pi^2k^2+\delta_k=\gamma_k$ for $k\le N_0$ and $-\lambda_k-d\pi^2k^2=\gamma_k$ for $k>N_0$. Theorem~\ref{thm:physical} gives the kernel $G$ of $T$ and the boundary-value problem \eqref{eq:gk-main} for $g_k$, hence \eqref{eq:transf}. Theorem~\ref{thm:main}(i) gives the isomorphism property of $T$. Proposition~\ref{prop:verify} gives $\widehat T_+=(I+K_+)D_\rho^{-1}$ with $K_+\in\mathcal S_2$ and $\rho=-d\pi^2/c=-d\pi/(\sqrt2\,\kappa)$, and Corollary~\ref{cor:fredholm} gives the bounded invertibility of $I+K_+$. Since $T=U_X^{-1}\widehat T_+U_Z$ with $U_X^{-1}=J^2$ and $U_Z=J^{-1}S$, and since $J=\pi\Lambda^{-1}$ in the sine basis, this is \eqref{eq:fredholm-factor} with $\mathcal K=K_+$.

		\emph{(iii).} Proposition~\ref{prop:finite}(c) gives $W_M>0$ and $K_M=g_M^*W_M^{-1}$. The functional $C$ is bounded on $X$ by Theorem~\ref{thm:main}(ii). For $y\in X$ the series $y_x(1)=\sqrt2\,\pi\sum_n(-1)^nny_n$ converges absolutely, so the identity of Corollary~\ref{cor:spring} holds on $X$ and gives \eqref{eq:forms-a}. With $z=T^{-1}y$, $\kappa\,Cy=\kappa\,\ell(z)=\kappa\sum_kz_k$, which is \eqref{eq:forms-b}. Theorem~\ref{thm:main}(ii) gives $Cy=\langle W^{-1}y,g\rangle$ with $g=\sum_kv_k$, and $v_k$ is the sequence of sine coefficients of $g_k$ by Theorem~\ref{thm:physical}; this is \eqref{eq:forms-c}. Proposition~\ref{prop:finite-limit}(c) gives $\|K_MP_M-C\|_{X^*}\to0$, which is \eqref{eq:forms-d}.
	\end{proof}

	\section{The finite Gramian as the generator of the Fredholm structure}
	\label{sec:architecture}
	
	This section isolates the logical architecture of the construction. The
	finite-dimensional pole-placement problem is solved first and exactly. The
	infinite-dimensional Fredholm operator is then obtained by taking the
	compatible limit of the same spectral maps in the energy coordinates. This
	order matters: it identifies the source of the Fredholm transformation and
	prevents the positive Gramian, the synthesis map, and the generalized
	Gramian from being mistaken for one another.
	
	\subsection{From an exact matrix identity to a Fredholm operator}
	\label{subsec:matrix-to-fredholm}
	
	At dimension $M$, the resolvent columns form the invertible matrix $V_M$.
	The identity
	\[
	A_MV_M+B_M\mathbf 1_M^*=V_M\Gamma_M
	\]
	therefore gives an exact similarity, while
	\[
	W_M=V_MV_M^*,\qquad
	K_M=g_M^*W_M^{-1}=\mathbf 1_M^*V_M^{-1}
	\]
	expresses the same pole-placement gain through the positive column Gramian.
	The Gramian formula is not a second design procedure: it is the quadratic
	representation of the gain already determined by the finite spectral map.
	The Schur-complement formula in Proposition~\ref{prop:finite}(d) makes
	this construction recursive in $M$.
	
	The compatible matrices $V_M$ are the finite sections of the synthesis
	operator $T$, whose columns are the resolvent vectors. Their unweighted
	limit is compact; consequently neither the limiting column Gramian nor
	the unweighted inverse matrices provide a bounded inverse on the pivot
	space. This is the precise obstruction to taking the limit in
	$K_M=g_M^*W_M^{-1}$ as if inversion were continuous.
	
	The way around this obstruction is not to replace the finite construction
	by a separately postulated Fredholm equation. Instead, one conjugates the
	same column maps by the unitary identifications of the weighted spaces:
	\[
	\widehat T_+=U_XTU_Z^{-1}.
	\]
	The model-specific estimates show that, after the harmless invertible
	diagonal normalization, this map is identity plus a Hilbert--Schmidt
	operator. Its finite sections are exactly the normalized versions of
	$V_M$. Completeness of the columns supplies injectivity; Fredholm index
	zero then gives bounded invertibility. The finite Gramian construction
	has thus generated the Fredholm transformation through a specific chain
	of exact algebra, compatible truncation, and energy-space normalization.
	
	\subsection{The four operators and their distinct roles}
	\label{subsec:four-operators}
	
	The following table records the objects that occur in the argument. The
	first two are the finite and infinite positive column Gramians. The
	Fredholm operator is a normalized column map, whereas the nonsymmetric
	generalized Gramian is a different operator used in the abstract
	spectral-backstepping dictionary.
	
	\begin{center}
		\small
		\begin{tabular}{|p{0.18\textwidth}|p{0.29\textwidth}|p{0.40\textwidth}|}
			\hline
			\textbf{Object} & \textbf{Definition / space} & \textbf{Role in the construction}\\
			\hline
			Finite positive Gramian
			$W_M$ & $V_MV_M^*$ on $E_M$; positive definite & Gives the exact finite gain
			$K_M=g_M^*W_M^{-1}$; it is the finite Gramian representation of pole placement.\\
			\hline
			Infinite positive column Gramian
			$W$ & $TT^*$ on the unweighted pivot space; positive, compact and trace class & Records the quadratic geometry of the infinite resolvent columns. Its compactness explains why the raw inverse-Gramian formula has no bounded pivot-space limit; its range is the energy space $X$.\\
			\hline
			Normalized Fredholm map
			$\widehat T_+$ & $U_XTU_Z^{-1}$; after diagonal normalization it is $I+$ compact (in this model, Hilbert--Schmidt) & Supplies the boundedly invertible change of coordinates on the energy scale. Its finite sections are the normalized versions of the original $V_M$.\\
			\hline
			Generalized Gramian
			$\Gamma_\infty$ & $-TD_b$ on $X$ & Gives the algebraic generalized-Gramian representation of the same feedback and satisfies the Sylvester identity on finite sine sums. It is generally nonsymmetric and is not $W$.\\
			\hline
		\end{tabular}
	\end{center}
	
	In particular, the passage from $W_M$ to $W$ is a passage of positive
	Gramians, whereas the passage from $V_M$ to $\widehat T_+$ is the one
	that yields the Fredholm isomorphism. The generalized Gramian
	$\Gamma_\infty$ enters through a different factorization of the feedback.
	Keeping these three infinite-dimensional objects distinct is essential
	for the correctness of the limiting argument.
	
	\subsection{What is inherited, and what is proved in the limit}
	
	The finite construction already provides the exact spectral identity,
	finite invertibility, the positive Gramian representation, and the
	one-step gain update. None of these facts alone implies an
	infinite-dimensional isomorphism: compactness of $T$ and $W$ makes that
	impossible on the unweighted pivot space. What must still be proved is
	that the normalized column maps have compact remainders in the weighted
	coordinates, that the columns are complete, and that the finite sections
	and their inverses converge in the relevant operator norm. These are the
	substantive infinite-dimensional steps established in
	Sections~\ref{sec:weights}--\ref{sec:fredholm} and
	Proposition~\ref{prop:finite-limit}.
	
	The resulting interpretation is precise. The finite-dimensional
	construction is generative in the algebraic sense; the weighted Fredholm
	analysis is the analytic mechanism that makes its limit invertible. The
	paper therefore does not identify a compact Gramian with a Fredholm
	operator, nor does it infer convergence of inverses from convergence of
	the finite matrices. It proves that the normalized finite spectral maps
	converge to a Fredholm isomorphism, and that this isomorphism defines the
	limiting feedback.
	
	
	\section{Comparison with Gagnon--Zhang}\label{sec:comparison}
	
	This section compares the present paper with the abstract spectral-assignability theory of Gagnon and Zhang \cite{GagnonZhang2026}
	(HAL hal-05532504, version~2 of 3 March 2026). Assumption, equation and section numbers below refer to that version; we write
	\textbf{[GZ]} for it. We first summarize what [GZ] proves, then give a precise dictionary (with proofs of the identities we use), then compare
	hypotheses, Gramians, finite-dimensional ingredients and kernels, and finally list what is not claimed.
	
	\subsection{What [GZ] prove}\label{subsec:gz-summary}
	
	\paragraph{Setting.} $\dot x=Ax+Bu$ on a Hilbert space $H$, with $A$ having compact resolvent and an orthonormal basis of eigenfunctions $\{\varphi_n\}_{n\in\mathbb Z}$, simple eigenvalues $\lambda_n$,
	\emph{admissible} unbounded $B:\mathbb C\to D(A^*)'$ (H1)--(H3). The eigenvalues grow superlinearly: $c(|n|+1)^{\alpha-1}\le|\lambda_{n+1}-\lambda_n|\le C(|n|+1)^{\alpha-1}$ with $\alpha>1$ and a gap estimate (H4); and the control coefficients are bounded above and below, $c\le|B^*\varphi_n|\le C$ (H5). The target spectrum $\{\tilde\lambda_n\}$ satisfies Assumption~1.2: the same spacing and gap conditions, and
	\begin{equation}\label{eq:gz-shift}
	c\le|\tilde\lambda_n-\lambda_n|\le C\qquad\text{for all }n .
	\end{equation}
	(The lower bound is not essential: Remark~1.1 and Lemma~A.1 treat $\tilde\lambda_n=\lambda_n$ separately. The \emph{upper} bound is.) Feedbacks live in $(H_{1/2})'$, where $H_s=D(|A-\beta|^s)$; the closed loop is posed on the pivot space $H$.
	
	\paragraph{Method and results.} With $b_n=B^*\varphi_n$ and $\chi_n:=(A-\tilde\lambda_nI)^{-1}B$, Proposition~4.1 shows that the infinite Cauchy system
	\begin{equation}\label{eq:gz-cauchy}
	\sum_{n}\frac{b_nk_n}{\lambda_n-\tilde\lambda_p}=-1\qquad(p\in\mathbb Z)
	\end{equation}
	has a unique solution $\{k_n\}\in\ell^\infty$, with $c\le|k_n|\le C$; the feedback is $K\varphi_n=k_n$. The proof uses the explicit inverse of the infinite Cauchy matrix (formula (40)); Proposition~4.2 shows that the associated operator $\check T$ and its inverse are bounded on $H$. Then $T=\tau_B\check T\tau_K$ is an isomorphism of $H$ with $T(A+BK)=\tilde AT$, $TB=\tilde B$ ($F$-equivalence, Theorem~2); $\{\chi_n\}$ is a Riesz basis of $H$ of eigenvectors of $A+BK$ with explicit biorthogonal family (Theorem~3, Corollary~5.1, Proposition~5.3); $K$ is the unique admissible feedback with this property (Proposition~5.4), and all solutions of the equivalence equation are described (Proposition~5.5). In Section~6 they \emph{define} the generalized Gramian algebraically,
	\begin{equation}\label{eq:gz-gramian}
	\Gamma_\infty\varphi_n=b_n\chi_n,\qquad K=-B^*\Gamma_\infty^{-1}\quad\bigl((61),(63)\bigr),
	\end{equation}
	and show that $\Gamma_\infty\in\mathcal L(H_s)$, $s\in[0,1-\tfrac1{2\alpha})$; the time-integral formulas $\Gamma_\infty=\int_0^\infty e^{-tA}BB^*e^{t\tilde A}dt$ (resp.\ with $-\int e^{tA}BB^*e^{-t\tilde A}$) are derived afterwards, under the additional Assumptions~1.3--1.5 ($\omega_-=\inf\operatorname{Re}\lambda_n>-\infty$ and the target spectrum completely to the left of $\sigma(A)$, or completely to the right) (Proposition~6.4). For skew-adjoint $A$ and $\tilde\lambda_n=\lambda_n-\lambda$ they recover the classical stabilization Gramian (Theorem~1, Corollary~6.1).
	
	\subsection{A dictionary}\label{subsec:dictionary}
	
	In our notation let $A=-D$ (so $\sigma(A)=\{-\lambda_n\}$), $\tilde\lambda_k=\gamma_k$, $b_n$ as before (real), $D_b=\operatorname{diag}(b_n)$, and $\chi_k:=(A_{-1}-\gamma_k)^{-1}B$.
	
	\begin{proposition}[Identities between the two constructions]\label{prop:dictionary}
		\begin{itemize}
			\item[i)] $\chi_k=-v_k$, hence the closed-loop eigenvectors of [GZ] are our resolvent columns up to sign, and $T=-[\chi_1\ \chi_2\ \cdots]$.
			\item[ii)] The characterizing relation $K\chi_k=-1$ of [GZ] (formula (45)) is our relation $Cv_k=1$. Consequently, if $K$ is a feedback of [GZ] and $C=\ell\circ T^{-1}$ ours for the same $(A,B,\{\gamma_k\})$, then $K=C$ on $\operatorname{span}\{\chi_k\}$.
			\item[iii)] The generalized Gramian \eqref{eq:gz-gramian} is $\Gamma_\infty=-\,T\,D_b$, and $-B^*\Gamma_\infty^{-1}=\ell\circ T^{-1}=C$ wherever $T$ and $D_b$ are invertible between suitable spaces.
			\item[iv)] The finite gains satisfy $K_MV_M=\bone_M^*$, i.e.\ $\sum_{n\le M}(K_M)_n\,b_n/(\lambda_n+\gamma_k)=1$ for $k\le M$: they are the Galerkin truncations of the Cauchy system \eqref{eq:gz-cauchy} (with $k_n\leftrightarrow(K_M)_n$).
			\item[v)] Under the relation $T_{\rm GZ}^{-1}\varphi_n=\tilde k_n\chi_n$ ((53), (55), (58) in [GZ]), $T=-T_{\rm GZ}^{-1}D_{\tilde k}^{-1}$: our synthesis operator is their $F$-equivalence $T_{\rm GZ}^{-1}$, up to the diagonal factor $-D_{\tilde k}^{-1}$.
		\end{itemize}
	\end{proposition}
	\begin{proof}
		(i) $(\chi_k)_n=b_n/(-\lambda_n-\gamma_k)=-(v_k)_n$. (ii) $C v_k=\ell(T^{-1}v_k)=\ell(e_k)=1$, i.e.\ $C\chi_k=-1$. (iii) $\Gamma_\infty e_n=b_n\chi_n=-b_nv_n=-TD_be_n$. For $y=Tz$, $\Gamma_\infty^{-1}y=-D_b^{-1}z$, so $-B^*\Gamma_\infty^{-1}y=B^*D_b^{-1}z=\sum_nb_n(z_n/b_n)=\ell(z)=Cy$. (iv) $(K_MV_M)_k=\sum_n(K_M)_nb_n/(\lambda_n+\gamma_k)=1$ by definition $K_M=\bone_M^*V_M^{-1}$; with $\lambda_n^{\rm GZ}=-\lambda_n$, \eqref{eq:gz-cauchy} reads $\sum_nb_nk_n/(\lambda_n+\gamma_p)=1$. (v) $T_{\rm GZ}^{-1}=[\tilde k_n\chi_n]=-TD_{\tilde k}$ by (i).
	\end{proof}
	
	So the two papers manufacture the \emph{same} feedback functional $\ell\circ T^{-1}$ from the same columns $\chi_k=-v_k$. They differ in which Gramian they attach to it: $\Gamma_\infty=-TD_b$ (non-symmetric) in [GZ], $W=TT^*$ (symmetric positive) here. Both are Gramian-type factorizations of one and the same feedback.
	
	\begin{proposition}[Uniqueness in the energy space]\label{prop:uniqueness}
		Assume (A1)--(A3). If $C'\in X^*$ is such that for every $k$ there is $h_k\in X\setminus\{0\}$ with $A_{-1}h_k+BC'h_k=\gamma_kh_k$, then $C'=C$.
	\end{proposition}
	\begin{proof}
		Since $\gamma_k\in\rho(A)$, $(\gamma_k-A_{-1})h_k=BC'h_k$ gives $h_k=(C'h_k)\,v_k$; as $h_k\ne0$, $C'h_k\ne0$, and applying $C'$ gives $C'v_k=1=Cv_k$. By (A1) $\operatorname{span}\{v_k\}=T(c_{00})$ is dense in $X$, and $C',C$ are continuous, so $C'=C$.
	\end{proof}
	This is the analogue, in the energy space and under (A1), of the uniqueness result [GZ, Proposition 5.4].
	
	\subsection{Comparison of the hypotheses}
	
	\capstartfalse
	\begin{table}[ht]
		\small\centering\renewcommand{\arraystretch}{1.2}\setlength{\tabcolsep}{4pt}
		\begin{tabular}{|p{2.45cm}|p{6.0cm}|p{6.0cm}|}
			\hline
			& [GZ] & This paper\\\hline
			State and feedback spaces & Pivot space $H$; $K\in(H_{1/2})'$ & Our proof uses the $L^2$ pivot and $X=H^2\cap H_0^1=H_{1/2}^{(L^2)}$. Under the separate $H^{-1}$ re-pivoting used for (H5), the same $X$ corresponds to $H_{3/4}^{(H^{-1})}$\\\hline
			Operator $A$ & Normal (skew-adjoint in Thm~1), orthonormal eigenbasis indexed by $\mathbb Z$, simple eigenvalues, (H4) with $\alpha>1$ & Self-adjoint, $\lambda_n\sim\pi^4n^4$ (so $\alpha=4$), indexed by $\mathbb N$\\\hline
			Control coefficients & $c\le|B^*\varphi_n|\le C$ (H5) in the chosen pivot & In $L^2$ modal coordinates $|b_n|=cn$; in the natural pivot $H^{-1}=D(A_0^{-1/4})$, $b_n^{\rm piv}=b_n/(n\pi)=(c/\pi)(-1)^n$, so the bounded-coefficient condition (H5) can be met\\\hline
			Target spectrum & $c\le|\tilde\lambda_n-\lambda_n|\le C$ (bounded shift; lower bound inessential) & $|\gamma_n-(-\lambda_n)|=d\pi^2n^2$ (unbounded shift)\\\hline
			Feedback coefficients & $\{k_n\}\in\ell^\infty$ in the [GZ] pivot basis (Prop.~4.1) & $\kappa_n$ in the $L^2$ sine basis satisfies $|\kappa_n|/n\to d\pi^2/c$; see the pivot note below\\\hline
			Key operator & Cauchy-type operator $\check T$ bounded invertible on $H$ (Prop.~4.2) & Weighted factorization $\widehat T_+=(I+\cK_+)D_\rho^{-1}$, $\cK_+\in\cS_2$; $T:Z\to X$ is an isomorphism and Hilbert--Schmidt on $L^2$\\\hline
			Dual/primal conditions & One isomorphism property suffices; the dual problem $\tilde T=T^{-1}$ is obtained by exchanging roles (Prop.~5.2) & Two weighted conditions (A1), (A2); formally, for $J=I$ (excluded here by $J\in\mathcal S_2$) one has $\widehat T_-=\widehat T_+^*$, so (A2) would follow from (A1)\\\hline
			Gramian & $\Gamma_\infty=-TD_b$ (algebraic definition; integral formula only under Assumptions~1.3--1.5) & Both are kept distinct: $W=TT^*$ is the positive compact column Gramian; $\Gamma_\infty=-TD_b$ is the generalized Gramian and satisfies the Sylvester identity\\\hline
			Integral/kernel formulas & Time integrals (Sec.~6.2); no spatial kernel & Spatial kernel $G(x,\xi)$ via fourth-order BVPs; kernel $\mathscr K$ of the Fredholm map\\\hline
			Direction & $F$-equivalence $\to$ eigenvector Riesz basis $\to$ Gramian representation & Finite Gramian $\to$ normalization $\to$ Fredholm limit $\to$ eigenvector Riesz basis\\\hline
		\end{tabular}
	\end{table}
	\capstarttrue
	
	The feedback-coefficient row must be read with the pivot basis in mind:
	$k_n$ in [GZ] are coefficients relative to an orthonormal basis in their
	chosen pivot, whereas $\kappa_n$ above are coefficients relative to the
	$L^2$ sine basis. Under the $H^{-1}$ re-pivoting, the normalized basis is
	$\psi_n=n\pi\phi_n$, so the present functional takes the values
	$C\psi_n=n\pi\kappa_n=O(n^2)$. Thus the two coefficient sequences are
	not directly comparable term by term; the separate pivot calculation is
	used only to check the normalization in (H5).

	The coefficient condition (H5) should not be declared violated merely
	from the $L^2$ modal coordinates. Let $A_0=\partial_x^4$ with hinged
	boundary conditions and use the alternative pivot
	$H^{-1}(0,1)=D(A_0^{-1/4})$. Here this notation means the
	extrapolation completion of $L^2(0,1)$ in the norm
	$\|A_0^{-1/4}f\|_{L^2}$ (equivalently, the dual of
	$D(A_0^{1/4})=H_0^1(0,1)$), not the literal domain of a bounded
	negative power. Its normalized eigenbasis is
	$\{n\pi\phi_n\}_{n\ge1}$, and the corresponding coefficients of the
	control vector in this pivot are
	\[
	b_n^{\rm piv}=\frac{b_n}{n\pi}
	=\frac{c}{\pi}(-1)^n,
	\]
	which are bounded above and below. Thus (H5) can be satisfied after this
	change of pivot. One must, however, keep the two Hilbert scales distinct:
	for the $H^{-1}$ pivot, the scale $H_s^{(H^{-1})}$ has the sine-series
	regularity of order $4s-1$, so the physical energy space
	$X=H^2\cap H_0^1$ corresponds to $s=3/4$, not $s=1/2$.
	The $H^{-1}$ calculation above verifies the coefficient normalization
	only; it does not by itself verify the feedback-space condition in [GZ].
	Indeed, in this pivot the orthonormal basis is $\psi_n=n\pi\phi_n$,
	and the feedback coefficients are $C\psi_n=n\pi\kappa_n=O(n^2)$. If
	the condition $C\in(H_{1/2})^{\prime}$ is imposed relative to this same
	pivot, its squared dual norm is equivalent (up to the finitely many head
	modes) to
	\[
	\sum_{n\ge1}\frac{|C\psi_n|^2}{1+|\lambda_n|}
	\asymp\sum_{n\ge1}1=\infty.
	\]
	Thus the $H^{-1}$ pivot repairs (H5), but does not simultaneously verify
	this feedback-dual requirement. In the $L^2$ pivot the feedback-dual
	condition is compatible with $|\kappa_n|=O(n)$, since
	$\sum_n|\kappa_n|^2/(1+|\lambda_n|)<\infty$, whereas (H5) fails
	there. Consequently neither pivot, as used here, verifies all the
	pivot-dependent hypotheses of [GZ] at once. Independently, our target
	also violates the uniform upper bound on the target-spectrum displacement
	in \eqref{eq:gz-shift}:
	\[
	|\gamma_n-(-\lambda_n)|=d\pi^2n^2\longrightarrow\infty
	\qquad(n>N_0).
	\]
	This spectral mismatch is independent of the pivot-dependent feedback
	regularity issue just identified: the target adds the unbounded
	second-order differential term $d\partial_{\xi}^2$.
	The eigenvalue spacing remains of order $n^3$ for both the plant and the
	target, so the gap scale is not the issue. Finally, the time-integral
	formulas of Proposition~6.4 in [GZ] require a lower spectral bound
	$\omega_->-\infty$ and a separation of the two spectra; here the
	parabolic spectrum is unbounded to the left. The algebraic definition
	\eqref{eq:gz-gramian}, however, remains meaningful and is treated below.
	
	\paragraph{What the weights measure.}
	The weights in the present proof are dictated by the size of the resolvent
	columns in the $L^2$ coordinates. On the stable diagonal,
	$|(v_k)_k|\asymp k^{-1}$, so $J=\operatorname{diag}(1/k)$ is the natural
	Hilbert--Schmidt normalization and the synthesis map becomes an
	isomorphism from $Z=H_0^1$ to $X=H^2\cap H_0^1$. This scaling statement
	belongs to the weighted construction carried out with the $L^2$ pivot.
	It should not be confused with the separate $H^{-1}$ pivot used above to
	check (H5): the Sobolev index of the same physical energy space changes
	from $1/2$ to $3/4$ when the pivot changes. The unbounded target shift
	is independent of this normalization and remains the explicit spectral
	obstruction in [GZ].
	
	\subsection{The generalized Gramian of [GZ] in the \texorpdfstring{KS}{KS} model}
	
	\begin{proposition}\label{prop:gz-model}
		In the KS model of Section~\ref{sec:model} (admissible $d$), $D_b:X\to Z$ is an isomorphism with $\|D_bx\|_Z=c\|x\|_X$. Hence $\Gamma_\infty=-TD_b$, defined on finite sums by \eqref{eq:gz-gramian}, extends to an isomorphism of the energy space $X=H_{1/2}^{(L^2)}$, and $-B^*\Gamma_\infty^{-1}=C$ on $X$, with $B^*x=\sum_nb_nx_n$.
	\end{proposition}
	\begin{proof}
		$\|J^{-1}D_bx\|^2=\sum_nn^2(cn)^2|x_n|^2=c^2\sum_nn^4|x_n|^2=c^2\|x\|_X^2$, and $D_b$ is onto $Z$ because $b_n\ne0$. As $T:Z\to X$ is an isomorphism (Proposition~\ref{prop:verify}), $\Gamma_\infty=-TD_b:X\to X$ is one. The identity with $C$ is Proposition~\ref{prop:dictionary}(iii); the functional $B^*x=\sum_nb_nx_n$ is bounded on $X$ because $(b_nn^{-2})\in\ell^2$.
	\end{proof}
	
	\begin{proposition}[Sylvester characterization of the generalized Gramian]
		\label{prop:sylvester}
		Let $\widetilde A=\operatorname{diag}(\gamma_n)$ and
		$\Gamma_\infty=-TD_b$, with $D_b=\operatorname{diag}(b_n)$ as above.
		Then, on finite sine sums,
		\begin{equation}\label{eq:sylvester-gramian}
		A_{-1}\Gamma_\infty-\Gamma_\infty\widetilde A=BB^*.
		\end{equation}
		Moreover, this identity characterizes $\Gamma_\infty$ uniquely among
		bounded maps $\mathcal G:X\to X$ for which
		$\mathcal G e_n\in\Dom(A_{-1})=X$ and the identity holds on
		$c_{00}$. In particular, the characterization is algebraic and does
		not use a backward semigroup.
	\end{proposition}
	\begin{proof}
		Write $\chi_n=(A_{-1}-\gamma_n)^{-1}B$. By the dictionary,
		$\chi_n=-v_n$ and $\Gamma_\infty e_n=b_n\chi_n$. Therefore
		\[
		(A_{-1}\Gamma_\infty-\Gamma_\infty\widetilde A)e_n
		=b_n(A_{-1}-\gamma_n)\chi_n=b_nB=BB^*e_n.
		\]
		This proves \eqref{eq:sylvester-gramian} on $c_{00}$, with both sides
		interpreted in $X_{-1}$: $A_{-1}\Gamma_\infty e_n$ and $b_nB$ belong to
		that extrapolation space. For uniqueness, suppose $\mathcal G$ is
		another bounded map with the stated domain property. Applying the
		Sylvester identity to $e_n$ gives
		$(A_{-1}-\gamma_n)\mathcal G e_n=b_nB$. Since
		$\gamma_n\in\rho(A)$, the extended resolvent
		$(A_{-1}-\gamma_n)^{-1}:X_{-1}\to X$ is well-defined, and hence
		$\mathcal G e_n=b_n(A_{-1}-\gamma_n)^{-1}B=b_n\chi_n
		=-b_nv_n=\Gamma_\infty e_n$. The finite sequences are dense in
		$X$, so boundedness gives $\mathcal G=\Gamma_\infty$ on $X$.
	\end{proof}
	
	Thus the \emph{definition} of the generalized Gramian in [GZ] makes
	sense in our model and extends to an isomorphism of $X=H_{1/2}^{(L^2)}$.
	The operators $W=TT^*$ and $\Gamma_\infty=-TD_b$ are distinct:
	$\Gamma_\infty$ is the generally nonsymmetric generalized Gramian,
	whereas $W$ is positive and compact on $L^2$ with $\operatorname{Ran}W=X$.
	The Sylvester identity \eqref{eq:sylvester-gramian} is valid on finite
	sine sums and does not use a backward semigroup. We make no claim that
	$W$ is a generalized Gramian in the sense of [GZ].
	
	\subsection{Finite-dimensional ingredients}
	
	The comparison with respect to finite-dimensional ingredients has to be stated carefully. Finite Cauchy matrices \emph{do} occur in [GZ]: the proof of Proposition~4.2 (Appendix B.2, formulas (85)--(89)) approximates the infinite Cauchy matrix by the finite matrices $C^N$ with explicit inverses and passes to the limit entrywise with explicit error bounds, and Step~A in Appendix~B.3 uses a truncated identity $J_n^N=1$ proved by a polynomial-interpolation argument. The difference is in the role they play. In [GZ] the finite sections are a device to verify that the explicit infinite inverse is an inverse and to evaluate sums; the feedback is \emph{defined} through the infinite system \eqref{eq:gz-cauchy}. Here the finite objects are the main objects: exact pole placement for every $M$, the gains $K_M$ with their Schur update (Proposition~\ref{prop:finite}), and convergence, in operator norm in weighted spaces, of the normalized finite coordinate maps and inverses, of $K_MP_M$ in $X^*$ and of Galerkin closed loops (Proposition~\ref{prop:finite-limit}). By Proposition~\ref{prop:dictionary}(iv), our $K_M$ are precisely the truncations of their Cauchy system; what is new in this paper is the study of their convergence in the energy topology in a regime where $k_n$ is unbounded.
	
	\subsection{The precise point of departure from [GZ]}
	
	The distinction from [GZ] is not that finite-dimensional Cauchy matrices
	are absent there, nor that the abstract equivalence between spectral
	assignability, backstepping and generalized-Gramian feedback is new here.
	Both points would overstate the contribution. The distinction is the role
	assigned to the finite-dimensional construction and the topology in which
	its limit is controlled.
	
	In [GZ], the infinite Cauchy system is the defining object for the
	feedback. Finite Cauchy matrices enter the proof as truncations used to
	verify the explicit inverse and evaluate the relevant sums. In the present
	paper, by contrast, every finite matrix $V_M$ already defines an exact
	closed-loop similarity, every $W_M$ is the corresponding positive
	finite-dimensional column Gramian, and every $K_M$ is an exact
	Gramian-form gain. The Schur-complement identity makes the family
	recursive, and the finite-dimensional gains are then followed as
	$M\to\infty$ in the dual of the energy space.
	
	The second difference is analytic rather than merely algebraic. The
	unweighted synthesis operator is compact, so its inverse cannot be the
	limit of the finite inverses in the pivot operator norm. The present proof
	identifies the weighted energy coordinates in which the same finite
	spectral maps become finite sections of an identity-plus-Hilbert--Schmidt
	operator. It proves convergence of those normalized sections and their
	inverses, and uses this convergence to obtain convergence of the gains
	and of the Galerkin closed-loop trajectories. Thus the new link is not a
	new abstract equivalence theorem; it is a finite-to-infinite realization
	of the Gramian-generated Fredholm map in an energy topology adapted to an
	unbounded spectral displacement.
	
	This qualification also clarifies the scope of the comparison. The
	$H^{-1}$ pivot calculation shows that (H5) need not fail, but the same
	pivot does not place the present feedback in the corresponding
	$(H_{1/2})'$ space; in the $L^2$ pivot the situation is reversed for these
	two conditions. In addition, the uniform upper bound on the
	target-spectrum displacement is violated by the quadratic tail shift.
	We do not conclude that no weighted extension of [GZ] is possible. Our
	result supplies one concrete weighted construction for this KS
	model and proves all of its required estimates.
	
	\subsection{Kernels}
	
	Section~6.2 of [GZ], ``An integral operator formulation'', concerns integrals \emph{in time} of semigroup orbits. [GZ] does not contain a spatial kernel $(Tz)(x)=\int_0^1G(x,\xi)z(\xi)d\xi$ with a boundary-value problem determining $G$; this is a statement about the scope of that paper, not a claim that such a kernel cannot be obtained there. The physical kernel theorem in Section~\ref{sec:main-results} gives the spatial kernel for the KS problem; it is distinguished from the Fredholm kernel $\mathscr K$ of Corollary~\ref{cor:fredholm} (Remark~\ref{rem:kernels}).
	
	\subsection{What each framework gives}
	
	[GZ] gives, in much greater generality: arbitrary superlinear growth $\alpha>1$, skew-adjoint and other normal $A$, the $F$-equivalence $T\in\mathcal L(H)$ with $TB=\tilde B$, a Riesz basis of eigenvectors in the pivot space with its biorthogonal family, uniqueness of $K$ and a description of all equivalences, and the connection to the classical stabilization Gramian. This paper gives: a regime with unbounded coefficients and shifts handled by weights, the finite-dimensional pole-placement level with its convergence theory, a Fredholm criterion reducing the weighted conditions to compactness plus completeness, completeness of the columns for every admissible gain via an entire-function argument, an explicit locally finite exceptional set, and a spatial kernel.
	
	\subsection{What is not claimed}
	
	\begin{itemize}
		\item We do not claim novelty for the equivalence between spectral assignability, generalized backstepping and generalized Gramian feedback in abstract settings, nor for the infinite-Cauchy-matrix approach to existence of the feedback; both are in [GZ].
		\item We do not claim that $W=TT^*$ is a generalized Gramian in the sense of [GZ]; Proposition~\ref{prop:dictionary}(iii) and Proposition~\ref{prop:gz-model} show that the two Gramians are different operators attached to the same feedback.
		\item We do not claim that their theorem cannot be extended to our regime (by weighted assumptions or other spaces). The $H^{-1}$ pivot makes (H5) hold but does not meet the corresponding $(H_{1/2})'$ feedback condition; the $L^2$ pivot has the opposite status for these two conditions. The stated uniform upper bound on the spectral displacement in \eqref{eq:gz-shift} also fails here.
		\item We do not claim that finite-dimensional approximations are absent from [GZ]; see the preceding subsection.
		\item We do not claim that the transformation is of Volterra type or that $G$ coincides with kernels of kernel-equation backstepping.
		\item The linear growth of the feedback coefficients is not merely numerical: the precise asymptotic $|\kappa_n|/n\to d\pi^2/c$ is proved in Theorem~\ref{thm:feedback}.
	\end{itemize}
	
	\subsection{Other related work}
	
	\emph{Rebarber.} The spectral assignability problem for unbounded scalar control was treated by Rebarber \cite{Rebarber1989} with cardinal functions; [GZ] avoid them, and so do we. \emph{Gramian stabilization.} The infinite-time stabilization Gramian for unbounded $B$ is due to Urquiza \cite{Urquiza2005} (see also Komornik \cite{Komornik1997}); it corresponds to $\tilde A=-A^*-\lambda I$ in [GZ] and requires a group, which parabolic problems do not provide. \emph{Quantitative Fredholm backstepping.} The recent paper \cite{GagnonHayatMarxXiangZhang2026} treats, according to its abstract, self-adjoint and skew-adjoint operators of order $>1$ with possibly unbounded control operators, with the uniqueness condition $TB=B$, and proves that the relevant family is an invertible Fredholm transformation of the eigenbasis, with a quantitative cost in the damping parameter $\lambda$. Structurally this resembles our $T=U_X^{-1}(I+\cK_+)U_Z$; the difference is that they shift the spectrum by a fixed $\lambda$, while we assign an unbounded sequence of shifts and include the finite-dimensional level, and we have no quantitative cost estimate in $\kappa$. See also \cite{GagnonHayatMarxXiangZhang2025}.
	\emph{Fredholm and Volterra transformations.} Coron--L\"u \cite{CoronLu2014,CoronLu2015} introduced Fredholm transformations for KdV and Kuramoto--Sivashinsky; for degenerate parabolic and heat equations see \cite{GagnonLissyMarx2021,GagnonHayatXiangZhang2022}. For the plant \eqref{eq:pde} with $\mu=0$, the target in \cite{CoronLu2015} is the plant operator shifted by a constant, and the feedback is bounded on $L^2(0,1)$. The target here has a different second-order coefficient, and the feedback is bounded on $H^2(0,1)\cap H_0^1(0,1)$ only. For a fourth-order beam, Smyshlyaev--Guo--Krstic \cite{SmyshlyaevGuoKrstic2009} use Volterra backstepping; the KS problem here is parabolic and our transformation is Fredholm.
	\emph{Finite-dimensional spectral boundary feedback.} In \cite{Munteanu2016IJC} the objective is local stabilization of semilinear parabolic equations by a finite-dimensional Dirichlet boundary feedback built from the unstable eigenvalues of the linearization, removing the linear-independence condition on boundary normal derivatives of the unstable eigenfunctions that appears in earlier eigenfunction-based designs. The present construction continues this finite-dimensional philosophy, but the feedback formulas are not algebraically identical, and the new issue is the limit $M\to\infty$, where finite transformations must converge in a topology compatible with the energy space.

	\section{Scope beyond the \texorpdfstring{KS}{KS} model}
	\label{sec:scope}
	
	The linearized KS equation is the model in which the complete construction is
	verified, but the mechanism is not tied to fourth-order eigenvalue growth
	at the level of its algebraic structure. The finite identity
	\[
	A_MV_M+B_M\mathbf 1_M^*=V_M\Gamma_M
	\]
	and the Gramian formula $K_M=g_M^*(V_MV_M^*)^{-1}$ only use the diagonal
	modal representation, nonzero control coefficients, distinct target
	poles, and invertibility of the finite Cauchy matrices. The analytic
	question for another differential operator is whether the corresponding
	infinite columns admit a weighted normalization with the same Fredholm
	properties.
	
	\subsection{A scaling test for other differential orders}
	
	Suppose, as a first asymptotic model, that
	\[
	\lambda_n\sim {a_0}n^\alpha,\qquad
	b_n\sim \kappa b_0\epsilon_n n^\beta,\qquad
	\gamma_k=-\lambda_k-\vartheta k^\sigma,
	\]
	where $\alpha>1$, $\vartheta>0$, and $\epsilon_n\in\{-1,1\}$. The
	scaling calculation in Proposition~\ref{prop:scaling} suggests the
	weights
	\[
	j_n=n^{-s},\qquad s=\sigma-\beta.
	\]
	Two preliminary requirements then become
	\[
	s>\frac12,
	\qquad
	2\sigma-\beta-\alpha< -\frac12.
	\]
	The first makes $J=\operatorname{diag}(j_n)$ Hilbert--Schmidt, which is
	exactly what makes the summation functional bounded on the weighted
	control-coordinate space. The second is the modal summability condition
	for the control vector to belong to the extrapolation space $X_{-1}$
	associated with the chosen energy scale. For the natural shift
	$\sigma=\alpha-2$, these inequalities reduce to
	\[
	\frac12<\alpha-2-\beta<\frac32.
	\]
	They provide a useful screening criterion when selecting a differential
	order, a boundary actuator, and a target differential perturbation.
	
	For the hinged KS model, $(\alpha,\beta,\sigma)=(4,1,2)$, so
	$s=1$ and both inequalities hold. This explains the appearance of the
	energy pair $Z=H_0^1$ and $X=H^2\cap H_0^1$ in the present realization.
	The calculation is a scaling test, not by itself a theorem of
	stabilization for every triple $(\alpha,\beta,\sigma)$.
	
	\subsection{What must be checked in a new model}
	
	A transfer of the method to another diagonal boundary-controlled system
	would require the following steps.
	\begin{itemize}
		\item[1)] Establish exact finite Cauchy invertibility and the finite
		intertwining identity. This gives the finite pole-placement gains
		and their Gramian representation.
		\item[2)] Choose weights from the diagonal asymptotics and prove that the
		resolvent columns belong to the proposed energy space and that the
		control operator belongs to its extrapolation space.
		\item[3)] Prove the off-diagonal Hilbert--Schmidt estimates for both
		normalized primal and dual column maps. The diagonal asymptotics
		alone do not imply these estimates.
		\item[4)] Prove completeness (or the equivalent weighted uniqueness
		condition) for the resolvent columns. Together with the
		index-zero Fredholm property, this gives the weighted
		isomorphisms.
		\item[5)] Verify compatibility of the finite sections with the normalized
		infinite map. Only then can one conclude convergence of the
		normalized inverses, gains, and closed-loop trajectories.
	\end{itemize}
	
	These requirements separate the algebraic part, which is robust under
	changes of differential order, from the analytic part, which depends on
	the precise eigenvalue growth, actuator coefficients, boundary
	conditions, and target spectrum. In particular, the entire-function
	completeness proof used here exploits the fourth-order spectral growth and
	must not be transferred to another model without a new argument. The
	same is true of the physical kernel formula: a different differential
	operator will lead to a different boundary-value problem for its kernel.
	
	Accordingly, the present paper establishes the full Gramian-to-Fredholm
	mechanism for the hinged KS model and identifies a concrete route
	to other operators. It does not claim a general stabilization theorem
	under the two scaling inequalities alone. A general theorem would need
	hypotheses that encode the weighted compactness and completeness steps,
	and each proposed PDE would still require verification of those
	hypotheses.
	

    \section{Finite-dimensional implementation and absence of destabilizing spillover}
\label{sec:implementation}

The construction has a direct finite-dimensional implementation, which is useful in practical applications. Fix
$M\geq N_0$ and consider the feedback obtained from the first $M$
modal coordinates,
\[
    u_M(t)=K_M P_M y(t),
    \qquad
    K_M=\mathbf 1_M^*V_M^{-1}
        =g_M^*W_M^{-1},
\]
where $V_M$, $g_M$ and $W_M$ are defined in Section~4.
We apply this feedback to the full KS equation, not merely to its
$M$-dimensional Galerkin approximation.

The modal equations of the resulting closed-loop system are
\[
\begin{aligned}
 \dot y_n&=-\lambda_n y_n+b_nK_M P_My,
       &&1\leq n\leq M,\\
 \dot y_n&=-\lambda_n y_n+b_nK_M P_My,
       &&n>M.
\end{aligned}
\]
The first $M$ coordinates are autonomous and satisfy the exact
finite-dimensional similarity
\[
 P_My(t)=V_Me^{t\Gamma_M}V_M^{-1}P_My(0).
\]
In particular, if
\[
 \nu_M:=\min_{1\leq k\leq M}(-\gamma_k)>0,
\]
then, for every $0<\rho<\nu_M$, there is a constant
$C_{M,\rho}>0$ such that
\begin{equation}
 |u_M(t)|
 \leq C_{M,\rho}e^{-\rho t}\|P_My(0)\|_{\mathbb C^M}.
\end{equation}

We next show that the remaining modes do not destabilize the
closed-loop system. Since $M\geq N_0$, one has
$\lambda_n>0$ for every $n>M$. Moreover,
$\lambda_n\sim\pi^4n^4$ and $|b_n|=cn$. For $n>M$, variation of
constants gives
\[
 y_n(t)=e^{-\lambda_nt}y_n(0)
       +b_n\int_0^t e^{-\lambda_n(t-s)}u_M(s)\,ds.
\]
Choose
\[
 0<\rho<\min\{\nu_M,\lambda_{M+1}\}.
\]
The preceding estimate on the control yields
\[
 |y_n(t)|
 \leq e^{-\lambda_nt}|y_n(0)|
 +C_{M,\rho}\frac{|b_n|}{\lambda_n-\rho}
       e^{-\rho t}\|P_My(0)\|_{\mathbb C^M}.
\]
Since
\[
 \frac{|b_n|}{\lambda_n-\rho}=O(n^{-3}),
 \qquad
 \sum_{n>M}n^4
       \left(\frac{|b_n|}{\lambda_n-\rho}\right)^2<\infty,
\]
we obtain, in the natural energy space
$X=H^2(0,1)\cap H_0^1(0,1)$,
\begin{equation}
 \|y(t)\|_X
 \leq C_{M,\rho}e^{-\rho t}\|y(0)\|_X,
 \qquad t\geq0.
\end{equation}
Thus every finite-dimensional controller with $M\geq N_0$
and the above pole-placement property exponentially stabilizes
the full KS system. The estimate is for each fixed $M$; no
uniformity of $C_{M,\rho}$ with respect to $M$ is asserted.

The reason is particularly transparent in block form:
\[
 \frac{d}{dt}
 \begin{pmatrix}P_My\\(I-P_M)y\end{pmatrix}
 =
 \begin{pmatrix}
 A_M+B_MK_M&0\\
 B_{>M}K_M&A_{>M}
 \end{pmatrix}
 \begin{pmatrix}P_My\\(I-P_M)y\end{pmatrix}.
\]
The high-frequency modes are forced by the boundary input, but
they do not enter the feedback law and hence do not act back on
the controlled low-frequency subsystem. Since the uncontrolled
tail is exponentially stable, this triangular structure rules out
destabilizing spillover. In this sense, the finite-dimensional
design is implementable on the full PDE without requiring
simultaneous control of all modes.

This conclusion complements the abstract spectral-assignment
framework of Gagnon--Zhang. The point here is not a claim of
general superiority, but an additional model-specific guarantee:
the exact finite Gramian gains constructed in this paper stabilize
the full KS equation, including the uncontrolled tail, at every
finite dimension $M\geq N_0$ for which the prescribed poles are
used. Combined with the convergence results proved above, this
provides both a finite-dimensional implementation and its
infinite-dimensional Fredholm limit.
	
	\section{Conclusion and open problems}\label{sec:conclusion}
	
	The paper establishes that the finite-dimensional Gramian pole-placement
	construction generates the infinite-dimensional Fredholm similarity. The
	finite level is the starting mechanism, not merely a computational
	approximation: for every dimension $M$, the resolvent-column matrix gives
	an exact similarity to the prescribed finite target matrix, while its
	positive column Gramian expresses the very same gain in Gramian form. The
	Schur-complement identity makes the construction recursive and compatible
	when one passes from $M$ to $M+1$. The prescribed target spectrum
	therefore determines a coherent family of finite transformations, not
	just a sequence of unrelated finite-dimensional controllers. In the infinite
	limit, the unweighted Gramian is compact and cannot be inverted boundedly
	on the pivot space. Weighted normalization of the same finite column maps, viewed through
	their infinite synthesis operator, produces an identity-plus-Hilbert--
	Schmidt Fredholm operator. Thus the Fredholm structure is inherited from
	the finite construction after the correct energy-space renormalization;
	it is not imposed independently at the infinite-dimensional level. Completeness
	of the columns gives injectivity, and the Fredholm index-zero property
	then yields the isomorphism needed to define the limiting feedback.
	
	For the hinged linearized KS equation, every step of this mechanism is
	verified: the weighted Fredholm properties and column completeness are
	proved for the model, the finite gains converge in the dual of the energy
	space, and the closed-loop generator is similar to the prescribed target.
	The target contains a genuine second-order differential perturbation,
	rather than a bounded spectral displacement, and the resulting boundary
	feedback has the explicit interpretation of a spring plus a spectral correction. The positive column Gramian and the generalized
	Gramian of spectral backstepping are identified as distinct operators
	associated with the same feedback; the latter also admits an algebraic
	Sylvester characterization that does not require a backward semigroup.

    The finite-dimensional construction is not merely a computational approximation of the infinite-dimensional feedback. Each finite Gramian gain defines a genuine controller for the full Kuramoto–Sivashinsky equation, and the resulting closed-loop system is exponentially stable without destabilizing spillover
	
	The limitations are equally important. For a different PDE, the weighted
	Fredholm properties and completeness of the corresponding resolvent
	columns must be established anew; the scaling exponents only indicate
	which weights may be appropriate. The present construction uses real
	simple target poles and yields a Fredholm transformation on energy
	coordinates, not a Volterra transformation or a kernel-equation
	backstepping map.
	
	Several questions remain open. These include complex or multiple target
	poles; other differential orders and boundary conditions; quantitative
	bounds on the similarity constant in terms of the diffusion parameter
	and its distance from the resonance set; and a common weighted framework
	that bridges the unweighted theory of \cite{GagnonZhang2026} and the
	weighted regime used here. For parabolic generators, it is also natural
	to seek an alternative to the time-integral formulas for generalized
	Gramians that rely on a backward semigroup.

    \section*{Acknowledgement}
The work of the I.M. was supported by a Fulbright grant no. 939. 

\section*{Declaration of generative AI and AI-assisted technologies in the manuscript preparation process}

The authors' problems, ideas, and results were developed with the assistance of Claude and ChatGPT in final theorem formulation, proofs, and drafting throughout the paper, under the authors' correction and complete verification. After using these tools, the authors reviewed and edited the content as needed and take full responsibility for the content of the published article.


\small
	\begin{thebibliography}{99}\scriptsize\itemsep=0pt\parsep=0pt\sloppy

\bibitem{BhanKrsticShi2026}
L. Bhan, M. Krstic and Y. Shi,
Rapid Fredholm stabilization of the Kuramoto--Sivashinsky equation with unrestricted, spatially-varying anti-diffusion.
Preprint, arXiv:2610.08764 (2026).

\bibitem{Cerpa2010}
E. Cerpa,
Null controllability and stabilization of the linear Kuramoto--Sivashinsky equation.
\emph{Commun. Pure Appl. Anal.} 9 (2010) 91--102.

\bibitem{CerpaGuzmanMercado2017}
E. Cerpa, P. Guzm\'an and A. Mercado,
On the control of the linear Kuramoto--Sivashinsky equation.
\emph{ESAIM Control Optim. Calc. Var.} 23 (2017) 165--194.

\bibitem{CoronLu2014}
J.-M. Coron and Q. L\"u,
Local rapid stabilization for a Korteweg--de Vries equation with a Neumann boundary control on the right.
\emph{J. Math. Pures Appl.} 102 (2014) 1080--1120.

\bibitem{CoronLu2015}
J.-M. Coron and Q. L\"u,
Fredholm transform and local rapid stabilization for a Kuramoto--Sivashinsky equation.
\emph{J. Differential Equations} 259 (2015) 3683--3729.

\bibitem{GagnonHayatMarxXiangZhang2025}
L. Gagnon, A. Hayat, S. Marx, S. Xiang and C. Zhang,
An abstract setting for the Fredholm backstepping transformation: self-adjoint case.
Preprint, HAL Id: hal-05354436 (2025).

\bibitem{GagnonHayatMarxXiangZhang2026}
L. Gagnon, A. Hayat, S. Marx, S. Xiang and C. Zhang,
Quantitative Fredholm backstepping and rapid stabilization.
Preprint, arXiv:2605.17941 (2026).

\bibitem{GagnonHayatXiangZhang2022}
L. Gagnon, A. Hayat, S. Xiang and C. Zhang,
Fredholm transformation on Laplacian and rapid stabilization for the heat equation.
\emph{J. Funct. Anal.} 283 (2022) 109664.

\bibitem{GagnonLissyMarx2021}
L. Gagnon, P. Lissy and S. Marx,
A Fredholm transformation for the rapid stabilization of a degenerate parabolic equation.
\emph{SIAM J. Control Optim.} 59 (2021) 3828--3859.

\bibitem{GagnonZhang2026}
L. Gagnon and C. Zhang,
Generalized backstepping and Gramian methods for spectral assignability in infinite dimension.
Preprint, HAL Id: hal-05532504, version~2 (2026).

\bibitem{Komornik1997}
V. Komornik,
Rapid boundary stabilization of linear distributed systems.
\emph{SIAM J. Control Optim.} 35 (1997) 1591--1613.

\bibitem{KrsticSmyshlyaev2008}
M. Krstic and A. Smyshlyaev,
\emph{Boundary Control of PDEs: A Course on Backstepping Designs}.
SIAM, Philadelphia (2008).

\bibitem{LasieckaTriggiani1983}
I. Lasiecka and R. Triggiani,
Stabilization and structural assignment of Dirichlet boundary feedback parabolic equations.
\emph{SIAM J. Control Optim.} 21 (1983) 766--803.

\bibitem{LasieckaTriggiani2000}
I. Lasiecka and R. Triggiani,
\emph{Control Theory for Partial Differential Equations: Continuous and Approximation Theories, Vol.~I}.
Cambridge University Press (2000).

\bibitem{LinGuo2002}
Y.-J. Lin Guo,
Null boundary controllability for a fourth order parabolic equation.
\emph{Taiwanese J. Math.} 6 (2002) 421--431.

\bibitem{LiuKrstic2001}
W.-J. Liu and M. Krstic,
Stability enhancement by boundary control in the Kuramoto--Sivashinsky equation.
\emph{Nonlinear Anal.} 43 (2001) 485--507.

\bibitem{Munteanu2016IJC}
I. Munteanu,
Stabilisation of parabolic semilinear equations.
\emph{Internat. J. Control} 90 (2017) 1063--1076.

\bibitem{Munteanu2019}
I. Munteanu,
\emph{Boundary Stabilization of Parabolic Equations}.
Birkh\"auser, Cham (2019).

\bibitem{Rebarber1989}
R. Rebarber,
Spectral assignability for distributed parameter systems with unbounded scalar control.
\emph{SIAM J. Control Optim.} 27 (1989) 148--169.

\bibitem{SmyshlyaevGuoKrstic2009}
A. Smyshlyaev, B.-Z. Guo and M. Krstic,
Arbitrary decay rate for Euler--Bernoulli beam by backstepping boundary feedback.
\emph{IEEE Trans. Automat. Control} 54 (2009) 1134--1140.

\bibitem{Urquiza2005}
J. M. Urquiza,
Rapid exponential feedback stabilization with unbounded control operators.
\emph{SIAM J. Control Optim.} 43 (2005) 2233--2244.

\bibitem{VazquezEtAl2026}
R. Vazquez, J. Auriol, F. Bribiesca-Argomedo and M. Krstic,
Backstepping for partial differential equations: A survey.
\emph{Automatica} (2026) 112572.

\end{thebibliography}
\end{document}